\documentclass[11pt,a4paper,reqno]{amsart}

\usepackage[T1]{fontenc}
\usepackage[utf8]{inputenc}
\usepackage{times}
\usepackage{amsmath,amssymb,amsthm}
\usepackage{graphicx}
\usepackage{enumitem}
\usepackage{xcolor}
\usepackage[a4paper,textwidth=5.4in,textheight=8.7in,centering]{geometry}
\usepackage[colorlinks=true,linkcolor=blue!55!black,citecolor=blue!55!black,urlcolor=blue!55!black]{hyperref}
\graphicspath{{figures/}}
\theoremstyle{plain}
\newtheorem{maintheorem}{Theorem}

\newtheorem{lemma}{Lemma}[section]
\newtheorem{proposition}{Proposition}[section]
\newtheorem{corollary}{Corollary}[section]
\theoremstyle{definition}
\newtheorem{definition}{Definition}[section]
\newtheorem{example}{Example}[section]
\newtheorem{question}{Question}[section]
\theoremstyle{remark}
\newtheorem{remark}{Remark}[section]
\numberwithin{equation}{section}
\makeatletter
\g@addto@macro\th@plain{\thm@notefont{\bfseries\upshape}}
\g@addto@macro\th@definition{\thm@notefont{\bfseries\upshape}}
\makeatother

\newcommand{\C}{\mathbb{C}}
\newcommand{\Q}{\mathbb{Q}}
\newcommand{\Z}{\mathbb{Z}}
\newcommand{\F}{\mathbb{F}}
\newcommand{\Zbar}{\overline{\mathbb{Z}}}
\newcommand{\Qtwo}{\mathbb{Q}_2}
\newcommand{\Qtwobar}{\overline{\mathbb{Q}}_2}
\newcommand{\cO}{\mathcal{O}}
\newcommand{\fm}{\mathfrak{m}}
\newcommand{\f}{\mathbf{f}}
\newcommand{\ord}{\operatorname{ord}}

\newcommand{\Par}[1]{\vspace{0.2cm}\paragraph{\bfseries #1.}}

\begin{document}

\title[Misiurewicz points of algebraic correspondences]{Misiurewicz points of algebraic correspondences:\\ existence, arithmetic and transversality}

\author[G.~Morales]{Gabriel Morales}
\address[G.~Morales]{Instituto de Matem\'atica Pura e Aplicada (IMPA), Estrada Dona Castorina 110, Jardim Bot\^anico, 22460-320 Rio de Janeiro, RJ, Brazil}

\email[G.~Morales]{gabriel.morales@impa.br}

\author[C.~Siqueira]{Carlos Siqueira}
\address[C.~Siqueira]{Instituto de Matem\'atica e Estat\'istica, Universidade Federal da Bahia, Av.~Milton Santos s/n, Campus de Ondina, 40170-110 Salvador, BA, Brazil}
\email[C.~Siqueira]{carlos.siqueira@ufba.br}

\date{December 11, 2026}



\begin{abstract}  The family of unicritical correspondences $(w-c)^q=z^p$ can be considered as a local form of algebraic correspondences near a singularity with local bidegree $(p,q)$. We study the corresponding Multibrot set $M_{p,q}$ and prove the existence of explicit Misiurewicz points for every pair $(p,q)$. We also show that Misiurewicz points are algebraic integers and form a countable subset of $M_{p,q}$. Moreover, every Galois conjugate of a Misiurewicz point belongs to $M_{p,q}$. The transversality conjecture is also proved for all integers $p>q\geq 1$, except when $p=2q$ and $q$ is divisible by $4$ and by an odd prime. The first pair in this set of exceptional cases is $(24,12)$.

The transversality condition is a key tool for understanding important phenomena in holomorphic dynamics such as renormalization and  the similarity between the Multibrot set and the associated Julia set at the corresponding Misiurewicz point. 

\end{abstract}

\maketitle

\section{Introduction}

Consider the quadratic family 
 $f_c(z)=z^2+c$. We say that $a\in \mathbb{C}$ is a \emph{Misiurewicz point} if $0$ is strictly preperiodic under $f_a$. Since the foundational work of Douady and Hubbard \cite{DH84,DH85}, it became well known that Misiurewicz points are amongst the best understood parameters: they are dense in the boundary of the Mandelbrot set and Tan Lei \cite{TanLei} proved the well known similarity between the Mandelbrot set and the corresponding Julia set near Misiurewicz parameters, a result that has recently been generalized, under a transversality condition, to the unicritical family of algebraic correspondences \cite{SiqueiraSimilarity}. This result had a far-reaching impact in the field, including the famous result of Shishikura \cite{Shishikura} proving that the Hausdorff dimension of the boundary of the Mandelbrot set is $2$, a proof that uses this similarity discovered by Tan Lei.
 
 The transversality property appears in several contexts and is not limited to the scope of this paper; see, for example, \cite{RiveraLetelier} for further investigations of this property for semihyperbolic parameters, and see also
\cite{vanStrien,Epstein,BuffEpstein,Levin,LSvS}.

\Par{Algebraic correspondences} By an algebraic correspondence we mean a multivalued map $z\mapsto w$ determined by a complex polynomial equation $P(z,w)=0$. Their study dates back to Fatou in the early twentieth century, but a systematic study started with Bullett and Penrose and their pioneering work \cite{BullettPenrose} on matings between quadratic maps and the modular group, presenting a connectedness locus which had long been conjectured to be homeomorphic to the Mandelbrot set, and recently confirmed by Bullett and Lomonaco \cite{BullettLomonacoII,BullettLomonacoIII}, together with Petersen and Roesch \cite{PetersenRoesch}. Matings of parabolic rational maps with Hecke groups were obtained by Bullett, Lomonaco, Lyubich and Mukherjee \cite{BLLM}. Lee, Lyubich, Makarov and Mukherjee showed that Schwarz reflections give rise to antiholomorphic correspondences and exhibit mating phenomena \cite{LLMMAdv,LLMMEns}.  Holomorphic correspondences related to Bers slices were studied by Mj and Mukherjee \cite{MjMukherjee}, and Teichm\"uller spaces and degenerations in spaces of algebraic correspondences by Luo, Mj and Mukherjee \cite{LuoMjMukherjee}. The ergodic theory of holomorphic correspondences has been developed by Dinh, Kaufmann and Wu \cite{DinhKaufmannWu} and by Bharali and Sridharan \cite{BharaliSridharan}. See also the surveys by Bullett, Lomonaco and Siqueira \cite{BLS}. Misiurewicz points appear implicitly for the family of matings introduced by Bullett and Penrose, since a holomorphic branch of the correspondence is hybrid equivalent to a quadratic map on its filled Julia set.

\Par{Previous results on the unicritical family} This family was introduced by Siqueira and Smania \cite{SiqueiraSmania}, in which they showed that Julia sets in the plane are projections of Julia sets of holomorphic maps of $\C^2$ which are stable by means of holomorphic motions; hyperbolicity, rigidity and the Hausdorff dimension of the Julia sets are studied in \cite{SiqueiraHyperbolic,SiqueiraHausdorff}. The key difference from single-valued maps is that under the correspondence a point now has many forward orbits. The filled Julia set $K_c$ is the set of the points which have at least one bounded forward orbit, and the Multibrot set $M_{p,q}$ is the parameter space consisting of all $c$ for which the critical point $0$ belongs to $K_c$; notice that $M_{2,1}$ is the standard Mandelbrot set $M$. According to \cite{SiqueiraMisiurewicz}, $a\in \mathbb{C}$ is a Misiurewicz point of the family when the critical point of $\f_a$ has exactly one bounded forward orbit, and this orbit is strictly preperiodic. The cycle on which the critical orbit lands is repelling, and $K_a$ coincides with the Julia set \cite{SiqueiraMisiurewicz}. Since \cite{SiqueiraSimilarity} it became known that $K_a$ is asymptotically self-similar about the points of the critical orbit and that, provided the transversality condition holds at $a$, the sets $M_{p,q}$ and $K_a$ are asymptotically similar about $a$.

\Par{Remark} In \cite{SiqueiraSimilarity} the transversality condition was proved for the pair $(4,2)$ and conjectured in general. The existence of Misiurewicz points for every pair $(p,q)$ was so far open, and this paper is the first to address this point. While this paper was being completed, Mandap proved a special case of the transversality conjecture \cite{Mandap}, namely all pairs $(p,q)$ which are coprime and $p>q\ge 2$. His proof, just like the former proof in the case $(4,2)$, uses the theory of valuations. The case $p=2q$ is essentially left open in \cite{Mandap}. This open case is addressed in the present paper. Our main results are Theorems~\ref{thm:A}--\ref{thm:D} below; Figures~\ref{fig:multibrot}--\ref{fig:preperiodic} illustrate them.

\subsection{Misiurewicz points}
\label{subsec:family}

If $p>q\ge 1$, then the unicritical family consists of the multivalued maps $\f_c$ given by $z\mapsto w$, where
\begin{equation}\label{eq:family}
(w-c)^q=z^p.
\end{equation}
The parameter $c$ varies in the complex plane. 

Let
\[
\nu=\frac{q}{p-q}.
\]

Notice that whenever $(w-c)^q=z^p$, we say that $w$ is an \emph{image of $z$} and $z$ is a \emph{preimage of $w$}. If $z\neq 0$, then $z$ has precisely $q$ images and if $w \neq c$, then $w$ has $p$ preimages. If $z$ is the critical point $0$, then it has only one image, the \emph{critical value} $c$. Similarly, the only preimage of the critical value is the critical point. 
A sequence of points $z_i$ for which $z_{i+1}$ is an image of $z_i$ is a forward orbit of the correspondence. The orbit is bounded if its points belong to a compact subset of the plane.

\begin{definition}[Multibrot set]\label{def:multibrot}
The \emph{Multibrot set} $M_{p,q}$ is the set of all parameters $c\in\C$ for which the critical point $0$ belongs to $K_c$.
\end{definition}

\begin{figure}[t]
\centering
\includegraphics[width=\textwidth]{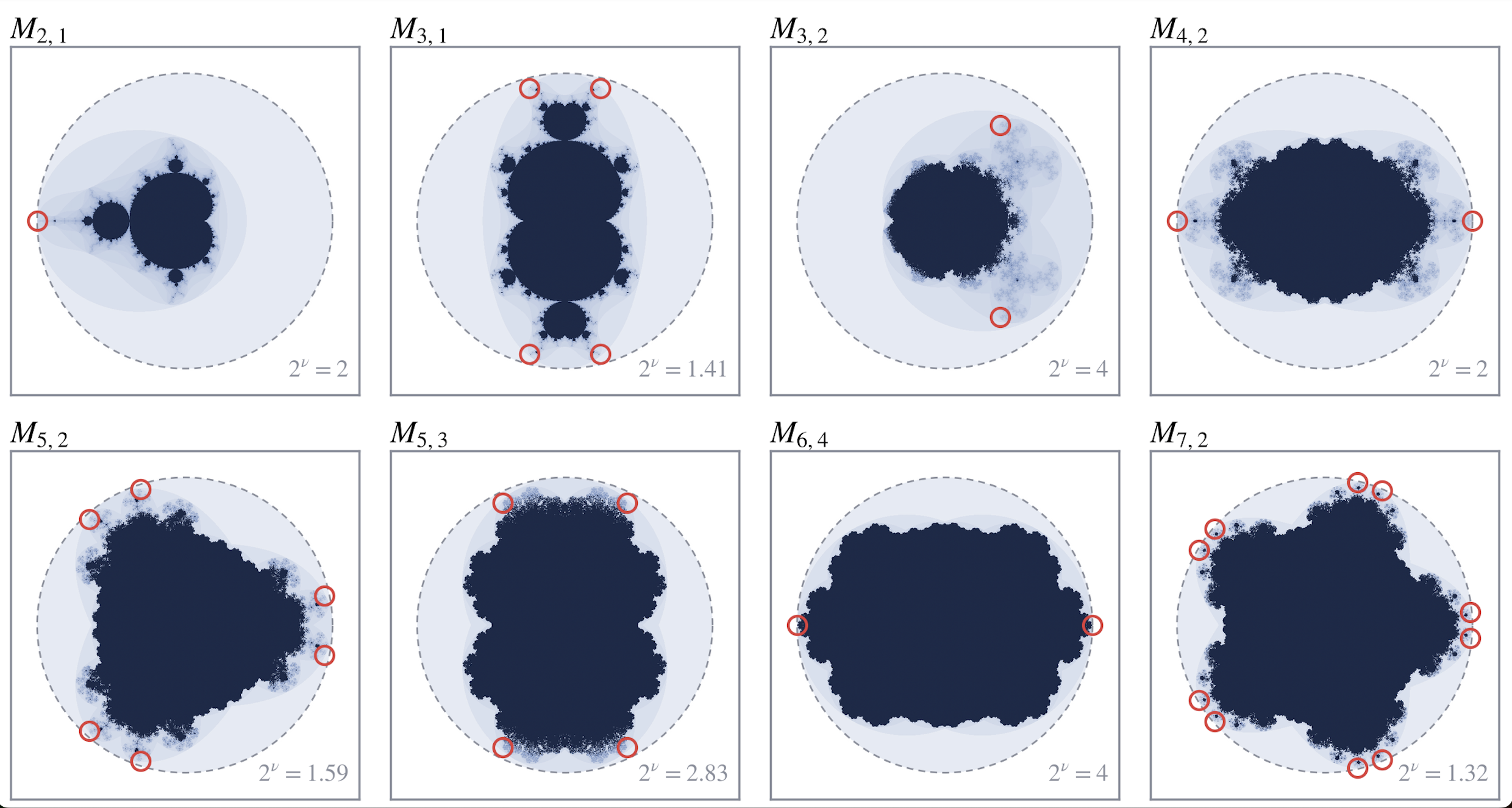}
\caption{The Multibrot sets $M_{p,q}$ of eight pairs $(p,q)$. The dashed circle has radius $2^{q/(p-q)}$, and the small circles mark the tips, the explicit Misiurewicz points of Theorem~\ref{thm:A}.}
\label{fig:multibrot}
\end{figure}

\begin{definition}[Misiurewicz point]\label{def:misiurewicz}
A parameter $a\in\C$ is a \emph{Misiurewicz point} if, under the correspondence $\f_a$, the critical point $0$ has exactly one bounded forward orbit and this orbit is strictly preperiodic: it is eventually periodic, but not periodic.
\end{definition}

If $a \in \mathbb{C}$ is a Misiurewicz point and $0,z_0,z_1,\dots$ denotes the unique bounded forward orbit of the critical point, then $z_0=a$ and $z_{j} = z_{j+n}$ for all $j\geq \ell$, where $\ell$ and $n$ are minimal with this property. The pair  $(\ell,n)$ is the \emph{type} of the Misiurewicz point $a$. By \cite[Theorem~D]{SiqueiraMisiurewicz}, the cycle formed by the points $z_\ell, \ldots, z_{\ell +n-1}$ is repelling.   By Lemma~\ref{lem:basic}, 
 $\ell\ge 1$.  We call $0,z_0,z_1,\dots$ the \emph{critical orbit} of $a$.

\begin{definition}[\bf Exit] Let $0,z_0,z_1,\dots$ denote the critical orbit of a Misiurewicz point. If the correspondence sends $z_i$ to $w$ and $w\neq z_{i+1}$, then we say that $w$ is an \emph{exit}. 

\end{definition}

For $c\in\C$, the \emph{escaping radius} $R_c$ is the largest real number $t$ such that $t^{p/q}=t+|c|$. By Lemma~\ref{lem:escape}, every bounded forward orbit of the correspondence is contained in the closed disk centered at the origin with radius $R_c$.

\begin{maintheorem}[Existence of Misiurewicz points]\label{thm:A}
Let $p>q\ge 1$ be integers.
\begin{enumerate}[label=\textup{(\arabic*)}]
\item Let $\vartheta\neq 1$ be a $p$-th root of unity and let $a\in\C$ satisfy $a^{p-q}=(\vartheta-1)^q$. Then $0,a,\vartheta a,\vartheta a,\dots$ is a bounded forward orbit of the critical point under $\f_a$, and $a$ is a Misiurewicz point if and only if none of the $q-1$ points $a+e^{2\pi i k/q}(\vartheta-1)a$, $0<k<q$, belongs to $K_a$; this is the case, in particular, when these points have modulus greater than $R_a$. Every Misiurewicz point of type $(1,1)$ is obtained in this way. At such a point the multiplier of the repelling fixed point $\vartheta a$ is $\lambda_a=(p/q)(1-\bar\vartheta)$, and the transversality condition \textup{(}Definition~\ref{def:transversality}\textup{)} holds.
\item Let $\vartheta=-1$ if $p$ is even, and $\vartheta=-e^{i\pi/p}$ or $\vartheta=-e^{-i\pi/p}$ if $p$ is odd. Then, for every solution $a$ of $a^{p-q}=(\vartheta-1)^q$, the $q-1$ points of \textup{(1)} have modulus greater than $R_a$. Hence $a$ is a Misiurewicz point of type $(1,1)$, with $|\lambda_a|\ge\sqrt3\,p/q$; there are $p-q$ such parameters when $p$ is even, and $2(p-q)$ when $p$ is odd.
\item The set $M_{p,q}$ is contained in the closed round disk of radius $2^\nu$ centered at the origin, and a parameter of modulus $2^\nu$ belongs to $M_{p,q}$ if and only if $p$ is even and it is one of the $p-q$ parameters of \textup{(2)}.
\end{enumerate}
\end{maintheorem}

We call the parameters of part (2), the solutions of
\begin{equation}\label{eq:tips}
a^{p-q}=(\vartheta-1)^q,\qquad \vartheta=-1\ \text{ if $p$ is even},\quad \vartheta=-e^{\pm i\pi/p}\ \text{ if $p$ is odd},
\end{equation}
the \emph{tips} of $M_{p,q}$; see Figure~\ref{fig:multibrot}. For the quadratic family the only tip is the point $-2$, the end of the real antenna of the Mandelbrot set. For even $p$ the tips are exactly the points of $M_{p,q}$ on the circle of radius $2^\nu$, the points where $M_{p,q}$ reaches farthest; for odd $p$ the set $M_{p,q}$ stays strictly inside that circle, and the tips lie on the smaller circle of radius $(2\cos(\pi/(2p)))^\nu$.

\begin{figure}[t]
\centering
\includegraphics[width=\textwidth]{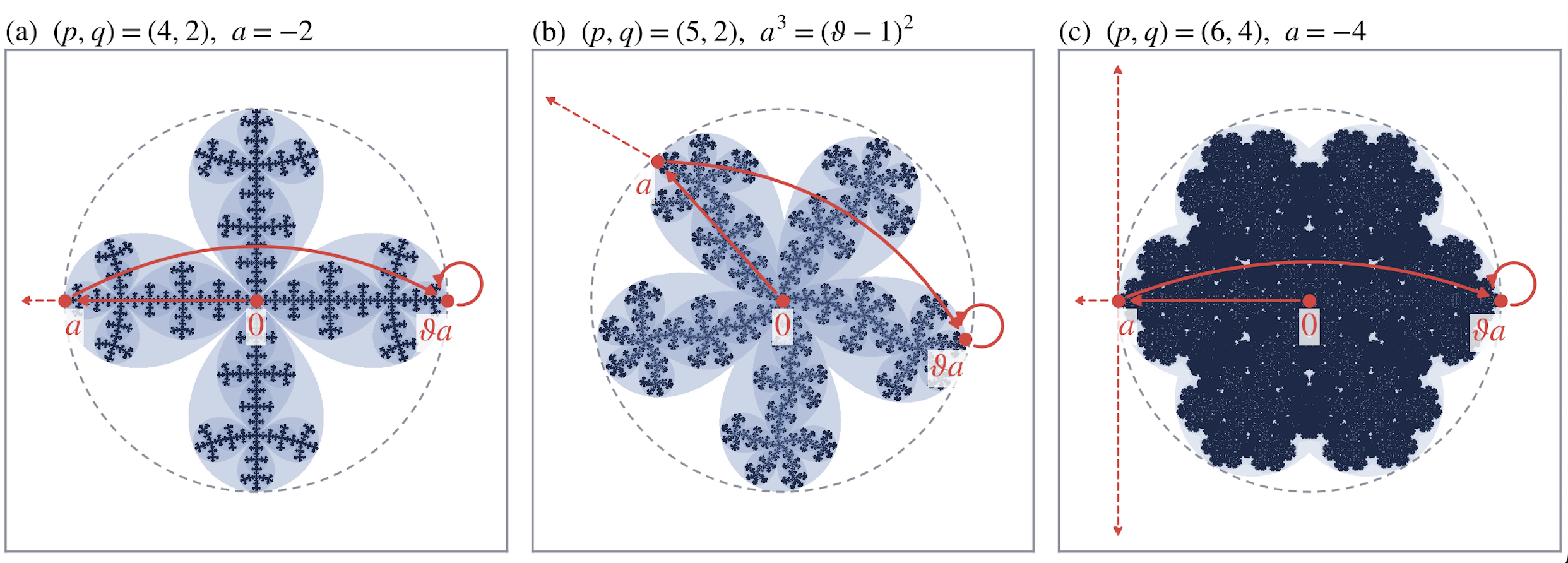}
\caption{The filled Julia set $K_a$ at a tip $a$, for three pairs $(p,q)$; in (b), $\vartheta=e^{6\pi i/5}$. The bounded orbit of the critical point is $0\mapsto a\mapsto\vartheta a\mapsto\vartheta a$. The dashed arrows point to the other images of $a$ and of $\vartheta a$, which lie outside the dashed circle, of radius $R_a$ (Theorem~\ref{thm:A}).}
\label{fig:julia}
\end{figure}

At a tip the critical orbit is simple: the critical point is sent to $a$, the critical value $a$ is sent to $\vartheta a$, and $\vartheta a$ is a fixed point of one of the branches of $\f_a$; see Figure~\ref{fig:julia}. The points $a$ and $\vartheta a$ have the same $q$ images. One of them is $\vartheta a$, and the other $q-1$ are the exits of the orbit (see Section~\ref{imsibex}); they lie outside the round disk which contains all the bounded orbits of $\f_a$. This is what makes the bounded orbit unique, and it is the only point of the construction where the choice of $\vartheta$ matters. The condition of part (1) can hold for other roots of unity; for instance, the four parameters $\pm1\pm i$ are Misiurewicz points of $M_{4,2}$ (Example~\ref{ex:other}).

\begin{maintheorem}[Arithmetic]\label{thm:B}
Let $p>q\ge 1$ be integers and let $a$ be a Misiurewicz point of the family \eqref{eq:family}, of type $(\ell,n)$, with critical orbit $0,z_0=a,z_1,\dots$.
\begin{enumerate}[label=\textup{(\arabic*)}]
\item The number $a$ is an algebraic integer, and so is every point $z_j$ of its critical orbit; the field $\Q(z_j:j\ge 0)$ is a number field.
\item Let $a'$ be a Galois conjugate of $a$. The critical point of $\f_{a'}$ has a bounded forward orbit $0,z_0'=a',z_1',\dots$ such that $z_i'=z_j'$ if and only if $z_i=z_j$. In particular $a'$ belongs to $M_{p,q}$, and $|a'|\le 2^\nu$. This orbit is strictly preperiodic, with $z_{j+n}'=z_j'$ exactly when $j\ge\ell$.
\item For all integers $\ell\ge 1$ and $n\ge 1$ there are finitely many Misiurewicz points of type $(\ell,n)$. In particular, the set of the Misiurewicz points is countable.
\item For every integer $d\ge 1$ there are finitely many Misiurewicz points of degree at most $d$ over $\Q$.
\end{enumerate}
Assertions \textup{(1)} and \textup{(4)}, and the first two sentences of \textup{(2)}, hold for every parameter for which the critical point has an eventually periodic forward orbit $0,z_0,z_1,\dots$, and the set of these parameters is countable.
\end{maintheorem}

\begin{figure}[b]
\centering
\includegraphics[width=.5\textwidth]{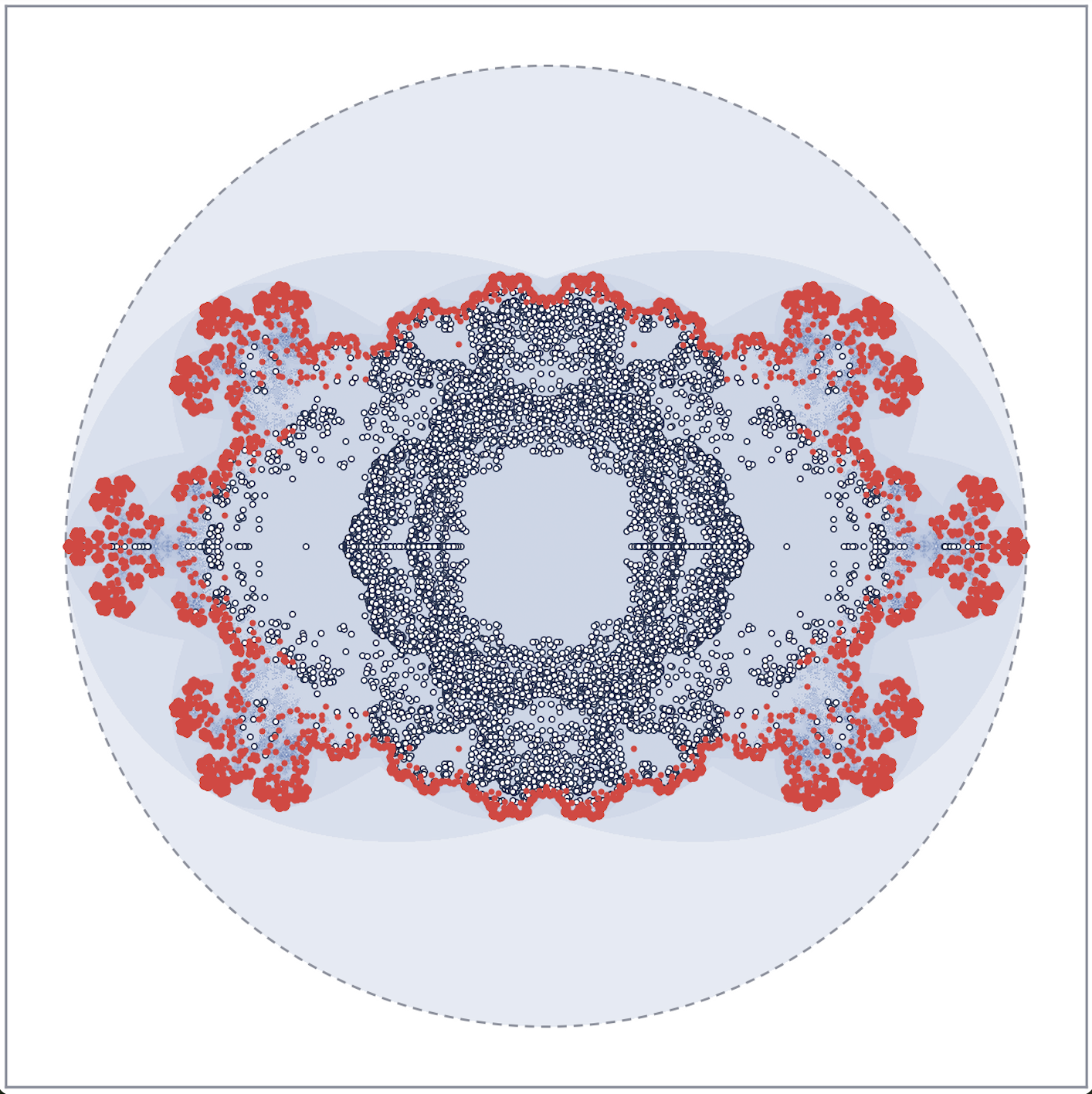}
\caption{The case $(p,q)=(4,2)$, where the images of $z$ are $c+z^2$ and $c-z^2$: the nonzero parameters $c$ for which the critical value has an orbit segment $z_0=c,z_1,\dots,z_m$, with $m\le 5$, such that $z_m=\vartheta z_i$ for some $i<m$ and some $\vartheta\in\{-1,i,-i\}$. Dots: those at which, numerically, the bounded orbit of the critical point is unique. Hollow circles: the others. The dashed circle has radius $2$, and $M_{4,2}$ is shown in light grey. See Question~\ref{que:galois}.}
\label{fig:preperiodic}
\end{figure}

Assertion (4) may be compared with the finiteness theorem of \cite{Ingram} for postcritically finite polynomials. Assertion (2) does not say that a Galois conjugate of a Misiurewicz point is again a Misiurewicz point: its critical point has a strictly preperiodic bounded orbit, but the uniqueness of this orbit is governed by inequalities, which field embeddings do not preserve. Indeed a strictly preperiodic bounded orbit of the critical point may coexist with other bounded orbits. For instance, the parameter $i$, which is a Misiurewicz point of the quadratic family, is not a Misiurewicz point of the family with $(p,q)=(4,2)$ (Example~\ref{ex:minus2}). Figure~\ref{fig:preperiodic} shows, for that family, the parameters with a preperiodic critical orbit of low type and, among them, the Misiurewicz points.

\begin{question}\label{que:galois}
Is every Galois conjugate of a Misiurewicz point a Misiurewicz point? More generally, among the parameters for which the critical point has a strictly preperiodic bounded orbit, such as those of Figure~\ref{fig:preperiodic}, is there a criterion, in terms of the equation which the parameter satisfies, which singles out the Misiurewicz points?
\end{question}

For $q=1$ the answer to both questions is positive for a trivial reason: the critical point has a single orbit.

\subsection{Transversality}
Let $a$ be a Misiurewicz point of type $(\ell,n)$. Near a point $z\neq 0$ the correspondence $\f_c$ is the union of $q$ univalent branches, the maps $z\mapsto\phi(z)+c$, where $\phi$ runs over the $q$ holomorphic determinations of $z^{p/q}$ near that point; compare \cite[Section~3]{SiqueiraSimilarity}. No point $z_j$ of the critical orbit is the critical point (Lemma~\ref{lem:basic}). Hence, for every $j\ge 0$, there is exactly one determination $\phi_j$ of $z^{p/q}$, defined and univalent on a round disk centered at $z_j$ which does not contain the origin, such that $\phi_j(z_j)=z_{j+1}-a$, and we put
\begin{equation}\label{eq:branches}
f_{j,c}(z)=\phi_j(z)+c .
\end{equation}
Thus $f_{j,c}$ is a univalent branch of $\f_c$, its domain does not depend on $c$, the value $f_{j,c}(z)$ is holomorphic in $(c,z)$, and $f_{j,a}(z_j)=z_{j+1}$: for the parameter $a$, the branches $f_{0,a},f_{1,a},\dots$ carry the critical value $a$ through the successive points $z_1,z_2,\dots$ of the critical orbit. For a parameter $c$ close to $a$ we apply the same branches to the critical value $c$, and define
\begin{equation}\label{eq:Fj}
F_0(c)=c,\qquad F_{j+1}(c)=f_{j,c}\bigl(F_j(c)\bigr)\quad(j\ge 0).
\end{equation}
Each $F_j$ is a holomorphic function on a neighborhood of $a$, which depends on $j$; it satisfies $F_j(a)=z_j$ and $\bigl(F_{j+1}(c)-c\bigr)^q=F_j(c)^p$, so that $c,F_1(c),\dots,F_j(c)$ is an orbit segment of the critical value of $\f_c$ (Lemma~\ref{lem:germs}). The function $W=F_{\ell+n}-F_\ell$ vanishes at $a$, because $z_{\ell+n}=z_\ell$.

\begin{definition}[Transversality]\label{def:transversality}
The \emph{transversality condition} holds at the Misiurewicz point $a$ if $W'(a)\neq 0$.
\end{definition}

This is the condition of \cite[Definition~3.1]{SiqueiraSimilarity}, where the function $W$ is denoted by $w$. It is equivalent to the condition $\xi'(a)\neq 1$, where $\xi(c)$ is the holomorphic continuation of the preperiodic point $a$, that is, the point close to $a$ which the branches $f_{0,c},\dots,f_{\ell-1,c}$ carry to the continuation of the repelling cycle: the critical value $c$ and the point $\xi(c)$, which coincide at $c=a$, move with different velocities (Proposition~\ref{prop:forms}).

\begin{maintheorem}[Transversality]\label{thm:C}
Let $p>q\ge 1$ be integers. Assume that one of the following conditions holds:
\begin{enumerate}[label=\textup{(\alph*)}]
\item $p\neq 2q$;
\item $p=2q$ and $q$ is not divisible by $4$;
\item $p=2q$ and $q$ is a power of $2$.
\end{enumerate}
Then the transversality condition holds at every Misiurewicz point of the family \eqref{eq:family}.
\end{maintheorem}

For $q=1$ this is the classical statement for the unicritical polynomials $z^p+c$, and for $(p,q)=(4,2)$ it is the theorem of \cite{SiqueiraSimilarity}; for coprime $p>q\ge 2$ see also \cite{Mandap}. Combining Theorem~\ref{thm:C} with the main theorem of \cite{SiqueiraSimilarity}, we obtain the following.

\begin{corollary}\label{cor:main}
Let $p>q\ge 1$ be as in Theorem~\ref{thm:C}, and let $a$ be any Misiurewicz point of the family \eqref{eq:family}, with multiplier $\lambda_a$. Then the sets $K_a$ and $M_{p,q}$ are asymptotically self-similar about $a$, with the same scale $\lambda_a$, and $M_{p,q}$ is asymptotically similar to $a+\mu_a(K_a-a)$ about $a$, where $\mu_a=1/(1-\xi'(a))$ \cite[Theorem~B]{SiqueiraSimilarity}.
\end{corollary}

The precise meaning of this assertion is given in \cite{SiqueiraSimilarity}. The pairs $(p,q)$ which Theorem~\ref{thm:C} does not cover are $p=2q$ with $q=2^e r$, where $e\ge 2$ and $r\ge 3$ is odd; the smallest one is $(p,q)=(24,12)$. For these we prove transversality for a large class of Misiurewicz points (Proposition~\ref{prop:two}).

The case $p=2q$ of Theorem~\ref{thm:C} rests on an algebraic statement which does not mention correspondences at all. When $p=2q$, the images of $z$ under $\f_c$ are the points $\sigma z^2+c$, where $\sigma$ is a $q$-th root of unity. Accordingly, let $\sigma_0,\dots,\sigma_{m-1}$ be roots of unity, and let
\begin{equation}\label{eq:rootsofunity-rec}
F_0(c)=c,\qquad F_{j+1}(c)=\sigma_jF_j(c)^2+c\quad(0\le j<m),
\end{equation}
polynomials in $c$ with coefficients in the ring generated by the $\sigma_j$. If $a$ is a Misiurewicz point of type $(\ell,n)$ of the family with $p=2q$, and $\sigma_j$ is the $q$-th root of unity such that $z_{j+1}=\sigma_jz_j^2+a$, then the functions $F_j$ of \eqref{eq:Fj} are these polynomials, and $a$ is a root of $F_{\ell+n-1}-\vartheta F_{\ell-1}$, where $\vartheta=z_{\ell+n-1}/z_{\ell-1}$ is a root of unity different from $1$; transversality at $a$ means that $a$ is a simple root of this polynomial (Proposition~\ref{prop:forms}). The case $\vartheta\neq-1$ is settled by the argument which proves Theorem~\ref{thm:C}(a), and the case $\vartheta=-1$ is the content of the following statement.

\begin{maintheorem}[Simple roots]\label{thm:D}
Let $\sigma_0,\dots,\sigma_{m-1}$ be roots of unity, let $F_0,\dots,F_m$ be the polynomials \eqref{eq:rootsofunity-rec}, and let $0\le i<m$. Suppose that $a\in\C$ satisfies $F_m(a)=-F_i(a)\neq 0$. If $i=0$, or if the order of $\sigma_{i-1}/\sigma_{m-1}$ is a power of $2$, or if no ratio $\sigma_j/\sigma_0$ with $0\le j\le m-1$ has order divisible by $4$, then $a$ is a simple root of $F_m+F_i$.
\end{maintheorem}

The proofs of Theorems~\ref{thm:C} and~\ref{thm:D} are arithmetic. For $p\neq 2q$ a congruence for the derivative, modulo the numerator of $p/q$ in lowest terms, reduces transversality to the fact that $1-\vartheta$ is a unit, or divides a prime number, for a root of unity $\vartheta\neq 1$; this is the natural extension of the classical argument for unicritical polynomials \cite{HutzTowsley}. For $p=2q$ and $\vartheta=-1$ this congruence gives no information, and we combine Hensel's lemma, in an unramified extension of the field of $2$-adic numbers, with Kronecker's theorem on the algebraic integers all of whose conjugates lie in the unit disk.

\section{Preliminaries}\label{sec:prelim}

We keep the notation of Section~\ref{subsec:family}. A finite sequence $z_0,z_1,\dots,z_N$ in which each term is an image of its predecessor is an \emph{orbit segment} of length $N$.

\subsection{Images, siblings and exits}\label{imsibex}
Let $z\neq 0$ and let $t$ be any solution of $t^q=z^p$. The images of $z$ under $\f_c$ are the $q$ points $c+e^{2\pi i k/q}t$ with $0\le k<q$, the vertices of a regular polygon centered at $c$ whose circumscribed circle has radius $|z|^{p/q}$. Two distinct images of the same point will be called \emph{siblings}; thus the siblings of a point $w\neq c$ are the points $c+e^{2\pi i k/q}(w-c)$ with $0<k<q$, obtained from $w$ by the nontrivial rotations of order $q$ about the critical value. Dually, a point $w\neq c$ has $p$ preimages, and all the points $\varsigma z$ with $\varsigma^p=1$ have the same images as $z$.
We say that the \textit{exits} of a forward orbit $(z_i)_{i\ge 0}$ are the siblings of the points $z_{i+1}$. The next statement is immediate, and we record it because it will be used pretty often.

\begin{lemma}\label{lem:exits}
Let $(z_i)_{i\ge 0}$ be a bounded forward orbit under $\f_c$. It is the only bounded forward orbit of $z_0$ if and only if none of its exits belongs to $K_c$.
\end{lemma}

\begin{proof}
If $(z_i')$ is another bounded forward orbit of $z_0$ and $i$ is the least index with $z_{i+1}'\neq z_{i+1}$, then $z'_{i+1}$ is an image of $z_i'=z_i$ other than $z_{i+1}$, that is, an exit, and it belongs to $K_c$. Conversely, if an exit $e$, an image of $z_i$, has a bounded forward orbit, then $z_0,\dots,z_i$ followed by this orbit is a second bounded forward orbit of $z_0$.
\end{proof}

\subsection{The escaping radius}
Recall that the \textit{escaping radius} $R_c$ is the largest real number $t$ such that $t^{p/q}=t+|c|$. The function $t\mapsto t^{p/q}-t-|c|$ is non-positive at $0$, decreasing up to $t=(q/p)^{\nu}$ and increasing afterwards. Hence, this function has exactly one zero beyond $(q/p)^\nu$, it is non-positive between $0$ and this zero and positive beyond it. Therefore $R_c$ is well defined. Moreover $R_c\ge 1$, as the function is non-positive at $t=1$, and $R_c$ is a continuous non-decreasing function of $|c|$. A nonnegative number $t$ is greater than $R_c$ exactly when $t^{p/q}-t-|c|>0$; in particular $|c|\le R_c$ if and only if $|c|^{p/q}\le 2|c|$, that is, if and only if $|c|\le 2^\nu$.

\begin{lemma}[Escape]\label{lem:escape}
Let $c\in\C$ and let $z$ be a point with $|z|>R_c$. Then every image $w$ of $z$ under $\f_c$ satisfies $|w|-|z|\ge|z|^{p/q}-|z|-|c|>0$, and every forward orbit of $z$ tends to infinity. Hence every bounded forward orbit (under $\f_c$) is contained in the closed round disk $\mathbb{D}(0,R_c)$ with radius $R_c$ and center $z=0$, and $K_c$ is the set of the points which have a forward orbit contained in $\mathbb{D}(0,R_c)$.
\end{lemma}

\begin{proof}
Since $|w-c|=|z|^{p/q}$, we have $|w|\ge|z|^{p/q}-|c|$, which gives the inequality; its right-hand side is positive and increases with $|z|$ beyond $R_c$. Along a forward orbit of $z$ the moduli therefore increase at each step by at least the positive number $|z|^{p/q}-|z|-|c|$.
\end{proof}

We call the closed round disk of radius $R_c$ centered at the origin the \emph{escape disk} of $\f_c$.

\begin{lemma}[{\cite[Lemma~5.3]{SiqueiraSimilarity}}]\label{lem:closed}
The set of the pairs $(c,z)$ with $z\in K_c$ is closed in $\C^2$.
\end{lemma}

In \cite{SiqueiraSimilarity} this set is written as a decreasing intersection of closed sets. With Lemma~\ref{lem:escape} the statement can also be seen directly: if $(c_k,z_k)$ converges to $(c,z)$ and $z_k\in K_{c_k}$, choose forward orbits $(z_k^i)_{i\ge 0}$ of $z_k$ under $\f_{c_k}$ in the closed round disks of radii $R_{c_k}$, which are bounded; after a diagonal extraction $z_k^i$ converges to a point $z^i$ for every $i$, and passing to the limit in $(z_k^{i+1}-c_k)^q=(z_k^i)^p$ shows that $(z^i)$ is a forward orbit of $z$ under $\f_c$ with $|z^i|\le R_c$, so that $z\in K_c$.

\begin{corollary}\label{cor:compact}
The Multibrot set $M_{p,q}$ is a compact subset of the closed round disk of radius $2^\nu$ centered at the origin, and it contains the closed round disk of radius $(q/p)^\nu(1-q/p)$ centered at the origin.
\end{corollary}

\begin{proof}
By Lemma~\ref{lem:closed} the set $M_{p,q}$ is closed. If $|c|>2^\nu$ then $|c|^{p/q}>2|c|$, hence $|c|>R_c$, and by Lemma~\ref{lem:escape} the critical value $c$, through which every forward orbit of the critical point passes, has no bounded forward orbit. Let now $r_0=(q/p)^\nu$ and $|c|\le r_0(1-q/p)$. If $|z|\le r_0$, every image $w$ of $z$ satisfies $|w|\le|c|+r_0^{p/q}=|c|+r_0\,q/p\le r_0$, so every forward orbit of the critical point is bounded.
\end{proof}

The radius $2^\nu$ is sharp when $p$ is even, by Theorem~\ref{thm:A}(3).

\subsection{The critical orbit of a Misiurewicz point}
Let $a$ be a Misiurewicz point, with critical orbit $0,z_0=a,z_1,z_2,\dots$, eventual period $n\ge 1$ and preperiod $\ell\ge 0$. The first lemma uses only the uniqueness of the bounded orbit.

\begin{lemma}\label{lem:coincide}
Let $a\in\C$ be a parameter for which the critical point has exactly one bounded forward orbit $0,z_0,z_1,\dots$ under $\f_a$. If $z_i=z_j$ for some $0\le i<j$, then $z_{i+m}=z_{j+m}$ for every $m\ge 0$.
\end{lemma}

\begin{proof}
Since $z_{j+1}$ is an image of $z_j=z_i$, the sequence $0,z_0,\dots,z_i,z_{j+1},z_{j+2},\dots$ is a forward orbit of the critical point, and it is bounded. By uniqueness it coincides with $0,z_0,z_1,\dots$, that is, $z_{i+m}=z_{j+m}$ for all $m\ge 0$.
\end{proof}

In particular, if $a$ is a Misiurewicz point and $z_{j+n}=z_j$ for some $j\ge 0$, then $z_{i+n}=z_i$ for all $i\ge j$; hence $\ell$ is also the least index $j$ such that $z_{j+n}=z_j$.

\begin{lemma}\label{lem:basic}
Let $a$ be a Misiurewicz point. Then:
\begin{enumerate}[label=\textup{(\arabic*)}]
\item $z_j\neq 0$ for every $j\ge 0$; in particular $a\neq 0$, and $z_{j+1}\neq a$ for every $j\ge 0$;
\item $\ell\ge 1$;
\item $z_{\ell+n}=z_\ell$ and $z_{\ell+n-1}=\vartheta z_{\ell-1}$, where $\vartheta$ is a $p$-th root of unity and $\vartheta\neq 1$;
\item the points $z_0,z_1,\dots,z_{\ell+n-1}$ are pairwise distinct.
\end{enumerate}
\end{lemma}

\begin{proof}
(1) If $z_j=0$ for some $j\ge 0$, then repeating the points $0,z_0,\dots,z_{j-1}$ indefinitely gives a periodic, hence bounded, forward orbit of the critical point. By uniqueness it is the critical orbit, which is therefore periodic, a contradiction. The last assertion follows from $(z_{j+1}-a)^q=z_j^p$.

(2) If $\ell=0$, then $z_n=z_0=a$, so $z_{n-1}^p=(z_n-a)^q=0$ and $z_{n-1}=0$, where $n-1\ge 0$, contradicting (1).

(3) The equality $z_{\ell+n}=z_\ell$ holds by the definition of $\ell$. We have $z_{\ell+n-1}^p=(z_{\ell+n}-a)^q=(z_\ell-a)^q=z_{\ell-1}^p$, and $z_{\ell-1}\neq 0$ by (1) and (2). Hence $\vartheta=z_{\ell+n-1}/z_{\ell-1}$ satisfies $\vartheta^p=1$. If $\vartheta=1$, then $z_{j+n}=z_j$ for all $j\ge\ell-1$, for $j=\ell-1$ by assumption and for $j\ge\ell$ by the definition of $\ell$, contradicting the minimality of $\ell$.

(4) Suppose that $z_i=z_j$ with $0\le i<j\le\ell+n-1$, and let $P=j-i$. By Lemma~\ref{lem:coincide}, $z_{m+P}=z_m$ for all $m\ge i$. Given $m\ge i$, choose $k$ so large that $m+kP\ge\ell$; then $z_{m+n}=z_{m+n+kP}=z_{m+kP}=z_m$. Hence $z_{m+n}=z_m$ for all $m\ge i$, so that $\ell\le i$ by the minimality of $\ell$. But then $P<n$ and $z_{m+P}=z_m$ for all $m\ge i$, which contradicts the minimality of $n$.
\end{proof}

We write $\vartheta=\vartheta_a$ for the root of unity of Lemma~\ref{lem:basic}. It describes the way in which the critical orbit becomes periodic: the last point $z_{\ell-1}$ of the preperiodic part and the last point $z_{\ell+n-1}=\vartheta_az_{\ell-1}$ of the cycle are distinct, and they have the same images, one of which is $z_\ell$. At the tips of Theorem~\ref{thm:A}, where $\ell=n=1$, it is the root of unity $\vartheta$ of \eqref{eq:tips}.

\begin{example}\label{ex:minus2}
Let $(p,q)=(4,2)$, so that the images of $z$ under $\f_c$ are $c+z^2$ and $c-z^2$, and let $a=-2$. Here $R_{-2}=2$. The critical point is sent to $-2$, the images of $-2$ are $2$ and $-6$, and these are also the images of $2$. Since $|{-6}|>R_{-2}$, the only bounded forward orbit of the critical point is $0,-2,2,2,\dots$, by Lemmas~\ref{lem:escape} and~\ref{lem:exits}. So $-2$ is a Misiurewicz point of type $(1,1)$, with $\vartheta_a=-1$; this is the example of \cite[Example~2.1]{SiqueiraMisiurewicz}, and the first panel of Figure~\ref{fig:julia}.

On the other hand the parameter $i$, which is a Misiurewicz point of the quadratic family, is not a Misiurewicz point of the correspondence with $(p,q)=(4,2)$. The images of $i$ are $i-1$ and $i+1$, and each of these two points has the image $-i$, whose images are again $i-1$ and $i+1$. Hence $0,i,i-1,-i,i-1,-i,\dots$ and $0,i,i+1,-i,i+1,-i,\dots$ are two distinct bounded forward orbits of the critical point.
\end{example}

\subsection{Branches along the critical orbit}
Let $a$ be a Misiurewicz point. Recall from \eqref{eq:branches} and \eqref{eq:Fj} the determinations $\phi_j$ of $z^{p/q}$ near the points $z_j$, normalized by $\phi_j(z_j)=z_{j+1}-a$, the branches $f_{j,c}=\phi_j+c$ of $\f_c$, and the functions $F_0(c)=c$, $F_{j+1}(c)=f_{j,c}(F_j(c))$. Every determination $\phi$ of $z^{p/q}$ satisfies $\phi(z)^q=z^p$, hence $\phi'(z)=(p/q)\,\phi(z)/z$. The functions $F_j$ can be described without reference to the branches.

\begin{lemma}\label{lem:germs}
Let $a$ be a Misiurewicz point. For every $j\ge 0$ the function $F_j$ is defined and holomorphic on a neighborhood of $a$, and
\begin{equation}\label{eq:germs}
F_j(a)=z_j\qquad\text{and}\qquad\bigl(F_{j+1}(c)-c\bigr)^q=F_j(c)^p .
\end{equation}
Moreover $(F_j)_{j\ge 0}$ is the only sequence of germs of holomorphic functions at $a$ which satisfies $F_0(c)=c$ and \eqref{eq:germs} for every $j\ge 0$.
\end{lemma}

\begin{proof}
We argue by induction on $j$. Suppose that $F_j$ is holomorphic on an open round disk centered at $a$ and that $F_j(a)=z_j$. After shrinking the disk, $F_j$ takes its values in the domain of $\phi_j$, so that $F_{j+1}(c)=\phi_j(F_j(c))+c$ is defined and holomorphic on the disk; moreover $F_{j+1}(a)=\phi_j(z_j)+a=z_{j+1}$, and $(F_{j+1}(c)-c)^q=\phi_j(F_j(c))^q=F_j(c)^p$. This proves the first assertion. For the uniqueness, suppose that $G$ is a germ at $a$ with $G(a)=z_{j+1}$ and $(G(c)-c)^q=F_j(c)^p$. Since $z_j\neq 0$, the function $F_j^p$ does not vanish near $a$, and it has exactly $q$ holomorphic $q$-th roots there, which differ by multiplication by the $q$-th roots of unity. Both $G(c)-c$ and $F_{j+1}(c)-c$ are such roots, and they take the same value $z_{j+1}-a$ at $a$; hence $G=F_{j+1}$.
\end{proof}

For $j\ge 0$ we put
\begin{equation}\label{eq:Du}
D_j=F_j'(a)\qquad\text{and}\qquad u_j=\frac{z_{j+1}-a}{z_j}.
\end{equation}

\begin{lemma}\label{lem:recursion}
For every $j\ge 0$ we have $u_j^q=z_j^{p-q}$ and
\begin{equation}\label{eq:recursion}
D_0=1,\qquad D_{j+1}=1+\frac pq\,u_j\,D_j .
\end{equation}
\end{lemma}

\begin{proof}
The first identity is given by the definition of the correspondence. Differentiating \eqref{eq:germs} at $c=a$ gives $q(z_{j+1}-a)^{q-1}(D_{j+1}-1)=p\,z_j^{p-1}D_j$. Multiplying by $z_{j+1}-a$ and using $(z_{j+1}-a)^q=z_j^p$ we get $q\,z_j^p(D_{j+1}-1)=p\,(z_{j+1}-a)\,z_j^{p-1}D_j$, and dividing by $q\,z_j^p\neq 0$ yields \eqref{eq:recursion}.
\end{proof}

\subsection{The transversality condition}
Let $a$ be a Misiurewicz point of type $(\ell,n)$. We denote by
\[
g_c=f_{\ell-1,c}\circ\dots\circ f_{0,c}\qquad\text{and}\qquad h_c=f_{\ell+n-1,c}\circ\dots\circ f_{\ell,c}
\]
the compositions of the branches along the preperiodic part of the critical orbit and along the cycle. For $c$ close to $a$, the map $g_c$ is defined and univalent on a neighborhood of $a$ which does not depend on $c$, the map $h_c$ is defined and univalent on a neighborhood of $z_\ell$ which does not depend on $c$, and both depend holomorphically on $c$. By construction $h_a$ fixes $z_\ell$, and by \cite[Theorem~D]{SiqueiraMisiurewicz} the cycle is repelling: the multiplier $\lambda_a=h_a'(z_\ell)$ satisfies $|\lambda_a|>1$. Since $\lambda_a\neq 1$, the implicit function theorem, applied to the fixed point $z_\ell$ of $h_a$, shows that the finite configuration formed by the cycle and by the preperiodic part of the orbit survives small perturbations of the parameter: there are an open round disk centered at $a$ and holomorphic functions $z_0(c),\dots,z_{\ell+n-1}(c)$ on this disk, with $z_j(a)=z_j$, such that
\begin{equation}\label{eq:continuation}
\begin{aligned}
f_{j,c}(z_j(c))&=z_{j+1}(c)\qquad(0\le j<\ell+n-1),\\
f_{\ell+n-1,c}(z_{\ell+n-1}(c))&=z_\ell(c),
\end{aligned}
\end{equation}
and these functions are unique near $a$. Indeed $z_\ell(c)$ is the fixed point of $h_c$ which continues $z_\ell$, and the other functions are obtained from it by applying the branches $f_{j,c}$ with $\ell\le j<\ell+n-1$ and the inverses of the branches $f_{j,c}$ with $j<\ell$. Thus $z_\ell(c)$ is a fixed point of $h_c$, whose multiplier $\lambda_c=h_c'(z_\ell(c))$ still satisfies $|\lambda_c|>1$ for $c$ close to $a$, and $g_c$ sends the point
\[
\xi(c)=z_0(c)
\]
to $z_\ell(c)$. The critical value $c$ lies in the domain of $g_c$, and we set
\[
y(c)=g_c(c).
\]
At $c=a$ the critical value coincides with $\xi(a)=a$, and $y(a)=z_\ell(a)$; for nearby parameters $y(c)$ is in general only close to $z_\ell(c)$. By the definition \eqref{eq:Fj} of the functions $F_j$,
\begin{equation}\label{eq:W}
\begin{gathered}
y(c)=F_\ell(c),\qquad h_c(y(c))=F_{\ell+n}(c),\\
W(c)=F_{\ell+n}(c)-F_\ell(c)=h_c(y(c))-y(c).
\end{gathered}
\end{equation}
The transversality condition $W'(a)\neq 0$ of Definition~\ref{def:transversality} has several equivalent forms. The first is that of \cite{SiqueiraSimilarity}; the second and the third express it through the motion of the points of the critical orbit, as in the classical case; the last one is the form in which it will be proved. It involves a function which we denote by $w$; it should not be confused with the function $w$ of \cite{SiqueiraSimilarity}, which is our $W$. Let $\vartheta=\vartheta_a$ be the root of unity of Lemma~\ref{lem:basic}, and let
\begin{equation}\label{eq:w}
w(c)=F_{\ell+n-1}(c)-\vartheta\,F_{\ell-1}(c),
\end{equation}
a holomorphic function near $a$ with $w(a)=z_{\ell+n-1}-\vartheta z_{\ell-1}=0$.

\begin{proposition}[Forms of the transversality condition]\label{prop:forms}
Let $a$ be a Misiurewicz point of type $(\ell,n)$. Then
\begin{equation}\label{eq:forms1}
W'(a)=(\lambda_a-1)\bigl(y'(a)-z_\ell'(a)\bigr),\qquad y'(a)-z_\ell'(a)=g_a'(a)\bigl(1-\xi'(a)\bigr),
\end{equation}
and
\begin{equation}\label{eq:forms2}
W'(a)=\frac pq\cdot\frac{z_\ell-a}{z_{\ell+n-1}}\cdot w'(a),\qquad\text{where } z_\ell-a\neq 0 .
\end{equation}
Consequently the following conditions are equivalent:
\begin{enumerate}[label=\textup{(\arabic*)}]
\item $W'(a)\neq 0$;
\item $y'(a)\neq z_\ell'(a)$: the point $y(c)$ and the fixed point $z_\ell(c)$ separate at nonzero speed;
\item $\xi'(a)\neq 1$: the critical value $c$ and the point $\xi(c)$ move with different velocities;
\item $w'(a)\neq 0$.
\end{enumerate}
\end{proposition}

\begin{proof}
Because $h_c$ fixes $z_\ell(c)$ we may write $W(c)=\bigl(h_c(y(c))-h_c(z_\ell(c))\bigr)-\bigl(y(c)-z_\ell(c)\bigr)$. Differentiate at $c=a$: as $y(a)=z_\ell(a)$, the two contributions of the parameter to the derivative of the first bracket are equal and cancel, and what is left is $\lambda_a(y'(a)-z_\ell'(a))$. This gives the first formula of \eqref{eq:forms1}. The same argument applied to $y(c)-z_\ell(c)=g_c(c)-g_c(\xi(c))$, where now $\xi(a)=a$, gives the derivative $g_a'(a)(1-\xi'(a))$ at $c=a$. As $\lambda_a\neq 1$ and $g_a$ is univalent, conditions (1), (2) and (3) are equivalent.

By Lemma~\ref{lem:recursion} applied with $j=\ell+n-1$ and with $j=\ell-1$, both of which are nonnegative by Lemma~\ref{lem:basic}, and since $z_{\ell+n}=z_\ell$ and $z_{\ell-1}=\vartheta^{-1}z_{\ell+n-1}$,
\[
D_{\ell+n}=1+\frac pq\cdot\frac{z_\ell-a}{z_{\ell+n-1}}\,D_{\ell+n-1},\qquad
D_\ell=1+\frac pq\cdot\frac{(z_\ell-a)\,\vartheta}{z_{\ell+n-1}}\,D_{\ell-1}.
\]
Subtracting, we get \eqref{eq:forms2}, because $W'(a)=D_{\ell+n}-D_\ell$ and $w'(a)=D_{\ell+n-1}-\vartheta D_{\ell-1}$. Finally $z_\ell\neq a$ by Lemma~\ref{lem:basic}, so (1) and (4) are equivalent.
\end{proof}

By \eqref{eq:forms1}, the constant $\mu_a$ of Corollary~\ref{cor:main}, which in the notation of \cite{SiqueiraSimilarity} is the quotient of $g_a'(a)$ by $y'(a)-z_\ell'(a)$, equals $1/(1-\xi'(a))$.

\section{Proof of Theorem~\ref{thm:A}: explicit Misiurewicz points}\label{sec:tips}

Throughout this section $\vartheta\neq 1$ is a $p$-th root of unity and $a$ is a complex number such that $a^{p-q}=(\vartheta-1)^q$; in particular $a\neq 0$.

\subsection{The parameters of type \texorpdfstring{$(1,1)$}{(1,1)}}\label{subsec:type11}
We prove part (1) of Theorem~\ref{thm:A}. We have $(\vartheta a-a)^q=(\vartheta-1)^qa^q=a^{p-q}a^q=a^p$, and $a^p=(\vartheta a)^p$ because $\vartheta^p=1$. Hence $w$ is an image of $a$ if and only if $(w-a)^q=(\vartheta a-a)^q$, if and only if $w$ is an image of $\vartheta a$: the points $a$ and $\vartheta a$ have the same images, namely the points $a+e^{2\pi i k/q}(\vartheta-1)a$ with $0\le k<q$, the one with $k=0$ being $\vartheta a$. Thus $0,a,\vartheta a,\vartheta a,\dots$ is a forward orbit of the critical point; it is bounded, and it is strictly preperiodic because $a\neq 0$ and $\vartheta\neq 1$. The critical point has the single image $a$, so the exits of this orbit are the images of $a$ other than $\vartheta a$ and the images of $\vartheta a$ other than $\vartheta a$, that is, the points
\begin{equation}\label{eq:exits11}
a+e^{2\pi i k/q}(\vartheta-1)a,\qquad 0<k<q.
\end{equation}
By Lemma~\ref{lem:exits} the orbit is the only bounded forward orbit of the critical point if and only if none of these points belongs to $K_a$, and by Lemma~\ref{lem:escape} a point of modulus greater than $R_a$ does not belong to $K_a$. This proves the first sentence of Theorem~\ref{thm:A}(1).

Conversely, let $b$ be any Misiurewicz point of type $(1,1)$, with critical orbit $0,z_0=b,z_1,\dots$. By Lemma~\ref{lem:basic}, $z_1=\vartheta_bz_0=\vartheta_bb$ and $z_2=z_1$, so that $(\vartheta_bb-b)^q=(z_2-b)^q=z_1^p=b^p$, and $b\neq 0$. Hence $b^{p-q}=(\vartheta_b-1)^q$, where $\vartheta_b\neq 1$ is a $p$-th root of unity: every Misiurewicz point of type $(1,1)$ is obtained as in Theorem~\ref{thm:A}(1). The remaining assertions of Theorem~\ref{thm:A}(1) are contained in the following lemma.

\begin{lemma}\label{lem:type11}
Suppose that $a$ is a Misiurewicz point. Then the following hold.
\begin{enumerate}[label=\textup{(\arabic*)}]
\item The parameter $a$ is of type $(1,1)$, with $z_1=\vartheta a$ and $\vartheta_a=\vartheta$ in the notation of Section~\ref{sec:prelim}.
\item The multiplier of the fixed point $\vartheta a$ is $\lambda_a=(p/q)(1-\bar\vartheta)$.
\item The fixed point $z_1(c)$ and the point $\xi(c)$ of \eqref{eq:continuation} are related by $\xi(c)=\bar\vartheta\,z_1(c)$, and
\[
\xi'(a)=\frac{q}{p-(p-q)\vartheta}.
\]
In particular $\xi'(a)\neq 1$: the transversality condition holds at $a$.
\end{enumerate}
\end{lemma}

\begin{proof}
The critical orbit of $a$ is the orbit $0,a,\vartheta a,\vartheta a,\dots$ described above, for which $n=1$ and, as $\vartheta a\neq a$, $\ell=1$; this is (1). Let $T=\phi_1$ be the determination of $z^{p/q}$ near $z_1=\vartheta a$ with $T(\vartheta a)=z_2-a=(\vartheta-1)a$, so that $f_{1,c}(z)=c+T(z)$ by \eqref{eq:branches}. Since $T'(z)=(p/q)T(z)/z$, the multiplier is $\lambda_a=T'(\vartheta a)=(p/q)(\vartheta-1)/\vartheta$, which is (2). The fixed point satisfies $z_1(c)=c+T(z_1(c))$, whence $z_1'(a)=1/(1-\lambda_a)$. The function $z\mapsto T(\vartheta z)$ is a determination of $z^{p/q}$ near $a$ which takes the value $(\vartheta-1)a=z_1-a$ at $a$; it is therefore $\phi_0$, so that $f_{0,c}(z)=c+T(\vartheta z)$, and therefore $f_{0,c}(\bar\vartheta z_1(c))=z_1(c)$. As $f_{0,c}$ is univalent near $a$, this means that $\xi(c)=\bar\vartheta z_1(c)$, and $\xi'(a)=\bar\vartheta/(1-\lambda_a)$. Substituting the value of $\lambda_a$ given by (2) we get the formula of (3). Moreover $\xi'(a)=1$ if and only if $1-\lambda_a-\bar\vartheta=0$, and $1-\lambda_a-\bar\vartheta=(1-\bar\vartheta)(1-p/q)$ is nonzero, so $\xi'(a)\neq 1$. By Proposition~\ref{prop:forms} the transversality condition holds.
\end{proof}

By Lemma~\ref{lem:type11}(3), the constant $\mu_a$ of Corollary~\ref{cor:main} is, at a Misiurewicz point of type $(1,1)$,
\begin{equation}\label{eq:tipconst}
\mu_a=\frac1{1-\xi'(a)}=\frac{p-(p-q)\vartheta}{(p-q)(1-\vartheta)}.
\end{equation}
In terms of the function $w$ of \eqref{eq:w}, which here is $F_1(c)-\vartheta c$, the recursion \eqref{eq:recursion} gives $w'(a)=D_1-\vartheta=(1-\vartheta)(1-p/q)$.

\subsection{The tips}\label{subsec:tips}
We prove part (2) of Theorem~\ref{thm:A}. Let now $\vartheta=-1$ if $p$ is even, and $\vartheta=-e^{i\pi/p}$ or $\vartheta=-e^{-i\pi/p}$ if $p$ is odd. Put $\kappa=|\vartheta-1|$ and $\theta=0$ if $p$ is even, $\theta=\pi/(2p)$ if $p$ is odd. For $\vartheta=-1$ and for $\vartheta=-e^{-i\pi/p}$ we have $\vartheta-1=-\kappa e^{-i\theta}$, with $\kappa=2\cos\theta$. For even $p$ we have $\vartheta=-1$, and for odd $p$ we take $\vartheta=-e^{-2i\theta}$. The other root $\vartheta=-e^{2i\theta}$ is dealt with by complex conjugation, which maps the orbits of $\f_a$ to those of $\f_{\bar a}$. Since $p\ge 3$ when $p$ is odd, $\theta\le\pi/6$, and $\sqrt3\le\kappa\le 2$, with $\kappa=2$ exactly when $p$ is even.

\begin{lemma}\label{lem:kappa}
We have $R_a\le|a|/(\kappa-1)$. Consequently every point of modulus greater than $|a|/(\kappa-1)$ has modulus greater than $R_a$.
\end{lemma}

\begin{proof}
From $a^{p-q}=(\vartheta-1)^q$ we get $|a|^{p/q}=\kappa|a|$, so a point $t=s|a|$ with $s>0$ satisfies $t^{p/q}=t+|a|$ if and only if $\kappa s^{p/q}=s+1$. The function $s\mapsto\kappa s^{p/q}-s-1$ is convex, is equal to $-1$ at $s=0$, and tends to infinity as $s$ goes to infinity, so it vanishes at exactly one positive number $s_*$, and $R_a=s_*|a|$. Moreover, for $s\ge 1$ we have $s^{p/q}\ge s$. Hence $\kappa s^{p/q}-s-1\ge(\kappa-1)s-1$, which is positive when $s>1/(\kappa-1)$. Also $1/(\kappa-1)\ge 1$ because $\kappa\le 2$. Therefore $s_*\le 1/(\kappa-1)$, and
\[
|z|>\frac{|a|}{\kappa-1}\quad\Longrightarrow\quad|z|>R_a.
\]
\end{proof}

\begin{lemma}\label{lem:uk}
For $0<k<q$ let $u_k=1+e^{2\pi i k/q}(\vartheta-1)$, so that the points \eqref{eq:exits11} are the points $a\,u_k$. Then $|u_k|>1/(\kappa-1)$.
\end{lemma}

\begin{proof}
We have $u_k=1-\kappa e^{i(\varphi_k-\theta)}$, where $\varphi_k=2\pi k/q$. Now
\[
|u_k|^2=1+\kappa^2-2\kappa\cos(\varphi_k-\theta),
\]
and the angle $\varphi_k-\theta$ lies between $2\pi/q-\theta$ and $2\pi-2\pi/q-\theta$, so its distance to the nearest multiple of $2\pi$ is at least $2\pi/q-\theta$.

If $p$ is even, then $\theta=0$, $\kappa=2$, and we need $|u_k|>1$. Here $\cos\varphi_k\le\cos(2\pi/q)<1$, since $q\ge 2$, so $|u_k|^2=5-4\cos\varphi_k>1$.

If $p$ is odd, then $2\pi/q-\theta>2\pi/p-\theta=3\theta$, and $3\theta\le\pi/2$, so $\cos(\varphi_k-\theta)<\cos3\theta=4\cos^3\theta-3\cos\theta=\tfrac12\kappa^3-\tfrac32\kappa$, and
\[
|u_k|^2>1+\kappa^2-\kappa^4+3\kappa^2=1+\kappa^2(4-\kappa^2)=1+4\sin^22\theta,
\]
using $\kappa^2(4-\kappa^2)=16\cos^2\theta\sin^2\theta$. It remains to check that $(1+4\sin^22\theta)(2\cos\theta-1)^2>1$ for $0<\theta\le\pi/6$. Write $\sigma=\sin^2(\theta/2)$. Then $2\cos\theta-1=1-4\sigma$, so $(2\cos\theta-1)^2\ge 1-8\sigma$ because $(1-x)^2\ge 1-2x$, and $4\sin^22\theta=16\sin^2\theta\cos^2\theta=64\,\sigma\cos^2(\theta/2)\cos^2\theta$. Hence
\begin{align*}
(1+4\sin^22\theta)(2\cos\theta-1)^2&\ge\bigl(1+64\,\sigma\cos^2(\theta/2)\cos^2\theta\bigr)(1-8\sigma)\\
&=1+8\sigma\bigl(8\cos^2(\theta/2)\cos^2\theta\,(1-8\sigma)-1\bigr).
\end{align*}
The three factors $\cos^2(\theta/2)$, $\cos^2\theta$ and $1-8\sigma$ decrease on the interval $(0,\pi/6]$, and at $\theta=\pi/6$ they equal $(2+\sqrt3)/4$, $3/4$ and $2\sqrt3-3$, respectively. So the product of these three factors times $8$ is at least $3\sqrt3/2>1$. Hence, the expression in parentheses is positive, which proves $|u_k|>1/(\kappa-1)$.
\end{proof}

\begin{proof}[Proof of Theorem~\ref{thm:A}(2)]
By Lemmas~\ref{lem:kappa} and~\ref{lem:uk}, the points \eqref{eq:exits11} have modulus greater than $R_a$. By Theorem~\ref{thm:A}(1) and Lemma~\ref{lem:type11}, the parameter $a$ is therefore a Misiurewicz point of type $(1,1)$, and $|\lambda_a|=(p/q)\kappa\ge\sqrt3\,p/q$. Finally, the equation $a^{p-q}=(-2)^q$ has $p-q$ solutions, and for odd $p$ the two numbers $(\vartheta-1)^q=(-\kappa)^qe^{\mp iq\theta}$ are distinct because $0<q\theta<\pi/2$, so that there are $2(p-q)$ tips.
\end{proof}

For the quadratic family the only tip is $a=-2$; for $(p,q)=(3,2)$ the tips are $3e^{i\pi/3}$ and $3e^{-i\pi/3}$; for $(p,q)=(4,2)$ they are $\pm2$; and for $(p,q)=(5,2)$ the tip with $\vartheta=-e^{i\pi/5}=e^{6\pi i/5}$ and argument $11\pi/15$, which is $a\approx-1.02723+1.14086\,i$, is the parameter of the second panel of Figure~\ref{fig:julia}. Figure~\ref{fig:multibrot} shows the tips in eight cases.

\begin{example}\label{ex:other}
The condition of Theorem~\ref{thm:A}(1) can hold for other roots of unity. Let $(p,q)=(4,2)$ and $\vartheta=i$, so that $a^2=(i-1)^2$ and $a=\pm(1-i)$. The image of $a$ other than $ia$ is $a(2-i)$, of modulus $\sqrt{10}$, whereas $R_a=\bigl(1+(1+4\sqrt2)^{1/2}\bigr)/2<2$. Hence $1-i$ and $-1+i$ are Misiurewicz points of $M_{4,2}$, with critical orbit $0,a,ia,ia,\dots$, and so are their complex conjugates, which correspond to $\vartheta=-i$. Similarly, for $(p,q)=(6,4)$ and $\vartheta=e^{2\pi i/3}$, the two solutions $a=\pm3e^{-i\pi/3}$ of $a^2=(\vartheta-1)^4$ are Misiurewicz points of $M_{6,4}$: the three points \eqref{eq:exits11} have modulus $3\,|1+i^k(\vartheta-1)|$ with $k=1,2,3$, which is greater than $4.5$, whereas $R_a<3.5$ because $3.5^{3/2}>6.5$.
\end{example}

\subsection{The circle of radius \texorpdfstring{$2^\nu$}{2 to the power nu}}\label{subsec:corners}
We prove part (3) of Theorem~\ref{thm:A}. By Corollary~\ref{cor:compact} the set $M_{p,q}$ is contained in the closed round disk of radius $2^\nu$ centered at the origin. Let $c$ be a parameter of modulus $2^\nu$. Since $|c|^{p/q}=2|c|$, we have $R_c=|c|$. By Lemma~\ref{lem:escape} a bounded forward orbit of the critical point stays in the closed round disk of radius $|c|$ centered at the origin. Every image $w$ of $c$ satisfies $|w-c|=2|c|$, and the only such point in that disk is $-c$. Hence $-c$ must be an image of $c$, that is, $(-2c)^q=c^p$. The images of $-c$ satisfy $|w-c|=2|c|$ as well, so $-c$ must be an image of itself, that is, $(-2c)^q=(-c)^p$. The two equations together force $(-1)^p=1$ and $c^{p-q}=(-2)^q$. Conversely, for even $p$ the solutions of this equation are the tips, which belong to $M_{p,q}$. Thus for even $p$ the tips are exactly the points of $M_{p,q}$ on the circle of radius $2^\nu$ centered at the origin, and for odd $p$ the set $M_{p,q}$ is contained in the open round disk bounded by this circle. This completes the proof of Theorem~\ref{thm:A}.

\section{Proof of Theorem~\ref{thm:B}: arithmetic of the Misiurewicz points}\label{sec:integers}

A complex number is an \emph{algebraic integer} if it is a root of a monic polynomial with coefficients in $\Z$. We denote by $\Zbar\subset\C$ the set of all algebraic integers and recall the following standard facts; see for instance \cite[Chapter~5]{AtiyahMacdonald}.
\begin{enumerate}[label=\textup{(A\arabic*)}]
\item $\Zbar$ is a subring of $\C$;
\item if $x\in\C$ is a root of a monic polynomial with coefficients in $\Zbar$, then $x\in\Zbar$;
\item $\Zbar\cap\Q=\Z$;
\item if $x\in\Zbar$, then the minimal polynomial of $x$ over $\Q$ has coefficients in $\Z$; consequently, if $K\subset\C$ is a subfield containing $x$ and $\jmath\colon K\to\C$ is a field embedding, then $\jmath(x)\in\Zbar$.
\end{enumerate}
For $x,y\in\Zbar$ and an integer $m\ge 1$ we write $x\equiv y\pmod m$ if $x-y\in m\Zbar$. By (A1) such congruences may be added and multiplied, and by (A3) for $x,y\in\Z$ this is the usual congruence of integers.

We shall use the valuative criterion for integrality. Let $K$ be a field. A subring $V\subset K$ is a \emph{valuation ring} of $K$ if for every $x\in K^\times$ we have $x\in V$ or $x^{-1}\in V$. To such a ring one associates the totally ordered abelian group $\Gamma=K^\times/V^\times$, written additively, with $xV^\times\ge yV^\times$ if and only if $x/y\in V$, and the valuation $\ord\colon K^\times\to\Gamma$, $\ord(x)=xV^\times$, which satisfies $\ord(xy)=\ord(x)+\ord(y)$, $\ord(x+y)\ge\min\{\ord(x),\ord(y)\}$ whenever $x+y\neq 0$, with equality if $\ord(x)\neq\ord(y)$, and $V\setminus\{0\}=\{x:\ord(x)\ge 0\}$.

\begin{lemma}[{\cite[Corollary~5.22]{AtiyahMacdonald}}]\label{lem:AM}
Let $A$ be a subring of a field $K$. The integral closure of $A$ in $K$ is the intersection of all the valuation rings of $K$ which contain $A$.
\end{lemma}

\subsection{Integrality}

\begin{proposition}\label{prop:integer}
Let $a\in\C$. Suppose that there is a sequence $(z_j)_{j\ge 0}$ of complex numbers which takes only finitely many values and such that $z_0=a$ and $(z_{j+1}-a)^q=z_j^p$ for all $j\ge 0$. Then $a$ and all the $z_j$ are algebraic integers, and $\Q(z_j:j\ge 0)$ is a number field.
\end{proposition}

\begin{proof}
Suppose that $a$ is not an algebraic integer, that is, that $a$ does not belong to the integral closure of $\Z$ in $\C$. By Lemma~\ref{lem:AM} there is a valuation ring $V$ of $\C$ such that $a\notin V$. Let $\ord\colon\C^\times\to\Gamma$ be the associated valuation; thus $\ord(a)<0$. We claim that for every $j\ge 0$
\begin{equation}\label{eq:valclaim}
z_j\neq 0,\qquad\ord(z_{j+1})<\ord(z_j)\le\ord(a)<0 .
\end{equation}
For $j=0$ we have $z_0=a\neq 0$ and $\ord(z_0)=\ord(a)<0$. Suppose that $z_j\neq 0$ and $\ord(z_j)\le\ord(a)<0$. Then $z_{j+1}-a\neq 0$ and $q\ord(z_{j+1}-a)=p\ord(z_j)$. As $p>q$ and $\ord(z_j)<0$, we get $p\ord(z_j)=q\ord(z_j)+(p-q)\ord(z_j)<q\ord(z_j)$, hence $q\ord(z_{j+1}-a)<q\ord(z_j)$, and therefore $\ord(z_{j+1}-a)<\ord(z_j)\le\ord(a)$, because $\Gamma$ is totally ordered. Since $\ord(z_{j+1}-a)\neq\ord(a)$, the element $z_{j+1}=(z_{j+1}-a)+a$ is nonzero and $\ord(z_{j+1})=\min\{\ord(z_{j+1}-a),\ord(a)\}=\ord(z_{j+1}-a)<\ord(z_j)$. This proves \eqref{eq:valclaim} by induction.

By \eqref{eq:valclaim} the values $\ord(z_j)$, $j\ge 0$, are pairwise distinct, so the $z_j$ are pairwise distinct. This contradicts the assumption that the sequence takes finitely many values. Hence, $a\in\Zbar$.

We have $z_0=a\in\Zbar$. If $z_j\in\Zbar$, then $z_{j+1}$ is a root of the monic polynomial $(X-a)^q-z_j^p$ with coefficients in $\Zbar$, hence $z_{j+1}\in\Zbar$ by (A2). The set $\{z_j:j\ge 0\}$ is finite and consists of algebraic numbers, so it generates a number field.
\end{proof}

\begin{proof}[Proof of Theorem~\ref{thm:B}(1)]
Let $a$ be a parameter for which the critical point has an eventually periodic forward orbit $0,z_0=a,z_1,\dots$; for instance, a Misiurewicz point with its critical orbit. Then $(z_j)_{j\ge 0}$ satisfies $(z_{j+1}-a)^q=z_j^p$ for all $j\ge 0$ and takes finitely many values, so that Proposition~\ref{prop:integer} applies.
\end{proof}

For later use we record the following consequence.

\begin{lemma}\label{lem:uj}
Let $a$ be a Misiurewicz point. Then the numbers $u_j=(z_{j+1}-a)/z_j$ of \eqref{eq:Du} are algebraic integers.
\end{lemma}

\begin{proof}
By Lemma~\ref{lem:recursion}, $u_j$ is a root of $X^q-z_j^{p-q}$, where $p-q\ge 1$ and $z_j\in\Zbar$ by Theorem~\ref{thm:B}(1). Hence $u_j\in\Zbar$ by (A2).
\end{proof}

\subsection{Galois conjugates}

\begin{lemma}\label{lem:galois}
Let $a$ be a parameter for which the critical point has an eventually periodic forward orbit $0,z_0=a,z_1,\dots$, let $K=\Q(z_j:j\ge 0)$, and let $\jmath\colon K\to\C$ be a field embedding. Then $0,\jmath(z_0),\jmath(z_1),\dots$ is a bounded forward orbit of the critical point under $\f_{\jmath(a)}$. Moreover $\jmath(z_i)=\jmath(z_j)$ if and only if $z_i=z_j$, and $\jmath(z_j)=0$ if and only if $z_j=0$. In particular $\jmath(a)$ belongs to $M_{p,q}$.
\end{lemma}

\begin{proof}
Applying $\jmath$ to the relations $z_0=a$ and $(z_{j+1}-a)^q=z_j^p$ we see that $0,\jmath(z_0),\jmath(z_1),\dots$ is a forward orbit of the critical point under $\f_{\jmath(a)}$. The two equivalences hold because $\jmath$ is injective. In particular the orbit takes finitely many values, so it is bounded, and $\jmath(a)\in M_{p,q}$.
\end{proof}

\begin{proof}[Proof of Theorem~\ref{thm:B}(2)]
Let $a$ be a parameter for which the critical point has an eventually periodic forward orbit $0,z_0=a,z_1,\dots$, and let $a'$ be a Galois conjugate of $a$, that is, a root of the minimal polynomial of $a$ over $\Q$. The field $K=\Q(z_j:j\ge 0)$ is a number field by Theorem~\ref{thm:B}(1), and the embedding of $\Q(a)$ into $\C$ which sends $a$ to $a'$ extends to a field embedding $\jmath\colon K\to\C$. Let $z_j'=\jmath(z_j)$. By Lemma~\ref{lem:galois}, $0,z_0'=a',z_1',\dots$ is a bounded forward orbit of the critical point under $\f_{a'}$ such that $z_i'=z_j'$ if and only if $z_i=z_j$, and $a'\in M_{p,q}$; the bound $|a'|\le 2^\nu$ is Corollary~\ref{cor:compact}. If $a$ is a Misiurewicz point of type $(\ell,n)$, then $z_{j+n}=z_j$ exactly when $j\ge\ell$, by Lemmas~\ref{lem:coincide} and~\ref{lem:basic}, and no $z_j$ vanishes; hence the same holds for $(z_j')$, which is therefore strictly preperiodic.
\end{proof}

\subsection{Finiteness}

\begin{lemma}\label{lem:finite}
Let $0\le i<j$ be integers. The set of the parameters $c$ for which the critical value has an orbit segment $z_0=c,z_1,\dots,z_j$ under $\f_c$ with $z_i=z_j$ is finite.
\end{lemma}

\begin{proof}
Let $\Pi_j=z_j-z_i$, a polynomial in $c,z_1,\dots,z_j$, where $z_0$ stands for $c$. For $k=j-1,\dots,0$ let $\Pi_k(c,z_1,\dots,z_k)$ be the product of the numbers $\Pi_{k+1}(c,z_1,\dots,z_k,w)$ over the $q$ roots $w$ of the monic polynomial $(w-c)^q-z_k^p$, counted with multiplicity. By the theorem on symmetric polynomials, $\Pi_k$ is a polynomial in $c,z_1,\dots,z_k$, and $\Pi_0$ is a polynomial in $c$. By construction $\Pi_0(c)=0$ if and only if an orbit segment as in the statement exists. The polynomial $\Pi_0$ is not identically zero: if $|c|>2^\nu$, no forward orbit of the critical point is bounded, by Corollary~\ref{cor:compact}, whereas an orbit segment as in the statement extends to an eventually periodic forward orbit of the critical value, because $z_i$ and $z_j$ have the same images, and such an orbit is bounded. Hence $\Pi_0$ has finitely many zeros.
\end{proof}

\begin{proof}[Proof of Theorem~\ref{thm:B}(3), (4) and of the last assertion]
If a forward orbit $0,z_0=c,z_1,\dots$ of the critical point is eventually periodic, then $z_i=z_j$ for some $0\le i<j$; this is clear if the orbit does not return to the critical point, and otherwise $z_k=0$ for some $k\ge 0$, so that $z_{k+1}=c=z_0$. By Lemma~\ref{lem:finite}, the set of the parameters for which the critical point has an eventually periodic forward orbit is therefore a countable union of finite sets. A Misiurewicz point of type $(\ell,n)$ satisfies $z_\ell=z_{\ell+n}$. Again, by Lemma~\ref{lem:finite}, there are finitely many of them. This proves (3).

For (4), let $a$ be a parameter for which the critical point has an eventually periodic forward orbit, and suppose that $a$ has degree $\delta\le d$ over $\Q$. By Theorem~\ref{thm:B}(1) and (A4), the minimal polynomial of $a$ is a monic polynomial with integer coefficients, and by Lemma~\ref{lem:galois} and Corollary~\ref{cor:compact} all its roots have modulus at most $2^\nu$. Hence, its coefficients are integers with absolute value at most $\binom{\delta}{k}2^{\nu k}$, $0\le k\le\delta$, and there are finitely many of these polynomials.
\end{proof}

\begin{remark}\label{rem:galois}
Theorem~\ref{thm:B}(2) does not assert that the orbit $(z_j')$ is the only bounded forward orbit of the critical point of $\f_{a'}$: by Lemma~\ref{lem:exits}, uniqueness is a property of the exits, and it is not an algebraic condition. Accordingly, the set of the Misiurewicz points is in general a proper subset of the set of the roots of the polynomials $\Pi_0$ of the proof of Lemma~\ref{lem:finite}; for $(p,q)=(4,2)$ the parameter $i$ is such a root which is not a Misiurewicz point (Example~\ref{ex:minus2}). In that case the images of $z$ are $c+z^2$ and $c-z^2$, a forward orbit of the critical value is determined by a sequence of signs, and the parameters for which this orbit satisfies $z_m=\vartheta z_i$, so that it can be continued periodically from the next step on, are the roots of explicit polynomials of degree $2^m$ in $c$ with coefficients in $\Z[i]$; see Lemma~\ref{lem:poly}. Figure~\ref{fig:preperiodic} shows these parameters for $m\le 5$.
\end{remark}

\section{Proof of Theorem~\ref{thm:C} for \texorpdfstring{$p\neq 2q$}{p different from 2q}: the cyclotomic argument}\label{sec:transversality}

Throughout this section and the next one, $d=\gcd(p,q)$ and
\[
p=dr,\qquad q=ds,
\]
so that $r>s\ge 1$ are coprime integers; in particular $r\ge 2$, and $r=2$ if and only if $p=2q$. Let $a$ be a Misiurewicz point of type $(\ell,n)$. We will use the same notation as in Section~\ref{sec:prelim}: the critical orbit $(z_j)$, the germs $F_j$, the numbers $D_j=F_j'(a)$ and $u_j$ of \eqref{eq:Du}, the root of unity $\vartheta=\vartheta_a\neq 1$ such that $z_{\ell+n-1}=\vartheta z_{\ell-1}$, and the function $w=F_{\ell+n-1}-\vartheta F_{\ell-1}$ of \eqref{eq:w}. By Proposition~\ref{prop:forms}, the transversality condition holds at $a$ if and only if $w'(a)\neq 0$.

The strategy is a classical divisibility argument. Since $a$ and the points of its critical orbit are algebraic integers, the number $s^{\ell+n-1}w'(a)$ is an algebraic integer, and the recursion \eqref{eq:recursion} determines it modulo $r$: it is congruent to $s^{\ell+n-1}(1-\vartheta)$. If $w'(a)$ vanished, the integer $r$ would divide $s^{\ell+n-1}(1-\vartheta)$ in the ring $\Zbar$, and the arithmetic of the numbers $1-\vartheta$ shows that this happens for $r=2$ and $\vartheta=-1$ only.

\subsection{Roots of unity}
The \emph{order} of a root of unity $\zeta$ is the least integer $m\ge 1$ with $\zeta^m=1$. For $m\ge 1$ let $\Phi_m(X)=\prod(X-\zeta)$, the product being taken over the roots of unity $\zeta\in\C$ of order $m$, be the $m$-th cyclotomic polynomial; its degree is $\varphi(m)$, where $\varphi$ is Euler's function. Recall that $\Phi_m\in\Z[X]$ and that $X^m-1=\prod_{e\mid m}\Phi_e(X)$; see \cite[Chapter~2]{Washington}.

\begin{lemma}\label{lem:cyclo1}
Let $m\ge 2$. If $m$ is a power of a prime number $\varpi$, then $\Phi_m(1)=\varpi$; otherwise $\Phi_m(1)=1$.
\end{lemma}

\begin{proof}
Dividing $X^m-1=\prod_{e\mid m}\Phi_e(X)$ by $X-1=\Phi_1(X)$ and evaluating at $X=1$ we obtain
\begin{equation}\label{eq:cycloprod}
m=\prod_{e\mid m,\ e>1}\Phi_e(1)\qquad(m\ge 2).
\end{equation}
For $m=\varpi^t$ this gives $\varpi^t=\prod_{i=1}^t\Phi_{\varpi^i}(1)$ for all $t\ge 1$, whence $\Phi_{\varpi^t}(1)=\varpi$ by induction on $t$. In general, let $m=\prod_i\varpi_i^{t_i}$ be the prime factorization of $m$. The divisors of $m$ which are prime powers contribute $\prod_i\varpi_i^{t_i}=m$ to the product in \eqref{eq:cycloprod}; hence the product of the numbers $\Phi_e(1)$ over the divisors $e>1$ of $m$ which are not prime powers equals $1$. For $e\ge 3$ the roots of $\Phi_e$ are non-real and come in complex conjugate pairs, so $\Phi_e(1)$ is a positive integer. Therefore each of these factors equals $1$; in particular $\Phi_m(1)=1$ if $m$ is not a prime power.
\end{proof}

A \emph{unit} of $\Zbar$ is an element $x\in\Zbar$ with $x^{-1}\in\Zbar$. By (A3), an integer $N\ge 2$ is not a unit of $\Zbar$.

\begin{corollary}\label{cor:units}
Let $\zeta$ be a root of unity of order $m\ge 2$.
\begin{enumerate}[label=\textup{(\arabic*)}]
\item If $m$ is not a power of a prime number, then $1-\zeta$ is a unit of $\Zbar$.
\item If $m$ is a power of a prime number $\varpi$, then $(1-\zeta)^{\varphi(m)}=\varepsilon\,\varpi$ for some unit $\varepsilon$ of $\Zbar$. In particular $1-\zeta$ is not a unit of $\Zbar$, and it divides $\varpi$ in $\Zbar$.
\end{enumerate}
\end{corollary}

\begin{proof}
Let $j$ be an integer coprime to $m$. Then $(1-\zeta^j)/(1-\zeta)=1+\zeta+\dots+\zeta^{j-1}$ belongs to $\Zbar$. If $j'\ge 1$ satisfies $jj'\equiv 1\pmod m$, then $\zeta=(\zeta^j)^{j'}$, and the same computation shows that $(1-\zeta)/(1-\zeta^j)$ belongs to $\Zbar$. Hence $1-\zeta^j=\varepsilon_j(1-\zeta)$ for a unit $\varepsilon_j$ of $\Zbar$. When $j$ runs over the integers $1\le j\le m$ coprime to $m$, the power $\zeta^j$ runs over the $\varphi(m)$ roots of unity of order $m$, so that
\[
\Phi_m(1)=\prod_{\substack{1\le j\le m\\ \gcd(j,m)=1}}(1-\zeta^j)=\varepsilon\,(1-\zeta)^{\varphi(m)},\qquad\varepsilon=\prod_j\varepsilon_j .
\]
The assertions follow from Lemma~\ref{lem:cyclo1}: in case (1) the right-hand side equals $1$, and in case (2) it equals $\varpi$, which is not a unit.
\end{proof}

\begin{lemma}\label{lem:divis}
Let $\vartheta\neq 1$ be a root of unity, let $r\ge 2$ and $s\ge 1$ be coprime integers and let $N\ge 0$ be an integer. If $s^N(1-\vartheta)\in r\Zbar$, then $r=2$ and $\vartheta=-1$.
\end{lemma}

\begin{proof}
Let $m\ge 2$ be the order of $\vartheta$, and write $s^N(1-\vartheta)=r\eta$ with $\eta\in\Zbar$. If $m$ is not a power of a prime number, then $1-\vartheta$ is a unit by Corollary~\ref{cor:units}, so $s^N/r=\eta/(1-\vartheta)$ belongs to $\Zbar\cap\Q=\Z$; this is impossible, because $r\ge 2$ is coprime to $s$. Hence $m$ is a power of a prime number $\varpi$, and $(1-\vartheta)^{\varphi(m)}=\varepsilon\varpi$ for a unit $\varepsilon$. If we raise the equality $s^N(1-\vartheta)=r\eta$ to the power $\varphi(m)$ we obtain
\[
\frac{s^{N\varphi(m)}\,\varpi}{r^{\varphi(m)}}=\varepsilon^{-1}\eta^{\varphi(m)}\in\Zbar\cap\Q=\Z .
\]
Since $\gcd(r,s)=1$, it follows that $r^{\varphi(m)}$ divides $\varpi$. As $r\ge 2$, we must have $\varphi(m)=1$ and $r=\varpi$. Now $m\ge 2$ and $\varphi(m)=1$ force $m=2$, so that $\vartheta=-1$ and $r=\varpi=2$.
\end{proof}

\subsection{A congruence for the derivative}

\begin{lemma}\label{lem:Delta}
For every $j\ge 0$ the number $\Delta_j=s^jD_j$ is an algebraic integer and $\Delta_j\equiv s^j\pmod r$.
\end{lemma}

\begin{proof}
Since $p/q=r/s$, the recursion \eqref{eq:recursion} multiplied by $s^{j+1}$ reads $\Delta_0=1$ and $\Delta_{j+1}=s^{j+1}+r\,u_j\,\Delta_j$. As $u_j\in\Zbar$ by Lemma~\ref{lem:uj}, the claim follows by induction on $j$.
\end{proof}

\begin{proposition}\label{prop:general}
Let $a$ be a Misiurewicz point of the family \eqref{eq:family}, of type $(\ell,n)$, and let $\vartheta=\vartheta_a$. Then
\begin{equation}\label{eq:congruence}
s^{\ell+n-1}\,w'(a)\equiv s^{\ell+n-1}(1-\vartheta)\pmod r .
\end{equation}
If $w'(a)=0$, then $r=2$ and $\vartheta=-1$, that is, $p=2q$ and $z_{\ell+n-1}=-z_{\ell-1}$. In particular, if $p\neq 2q$, then the transversality condition holds at every Misiurewicz point.
\end{proposition}

\begin{proof}
By Lemma~\ref{lem:Delta},
\begin{align*}
s^{\ell+n-1}\,w'(a)&=\Delta_{\ell+n-1}-\vartheta\,s^n\Delta_{\ell-1}\\
&\equiv s^{\ell+n-1}-\vartheta\,s^ns^{\ell-1}=s^{\ell+n-1}(1-\vartheta)\pmod r .
\end{align*}
If $w'(a)=0$, then $s^{\ell+n-1}(1-\vartheta)\in r\Zbar$, and Lemma~\ref{lem:divis} gives $r=2$ and $\vartheta=-1$. Since $r>s\ge 1$, the equality $r=2$ means $s=1$, that is, $p=2q$. The last assertion follows from Proposition~\ref{prop:forms}.
\end{proof}

Proposition~\ref{prop:general} proves Theorem~\ref{thm:C}(a). For $q=1$ we have $s=1$ and $r=p$, the functions $F_j$ are the polynomials $F_{j+1}=F_j^p+c$, and the congruence \eqref{eq:congruence} reads $w'(a)\equiv 1-\vartheta\pmod p$. This is the classical algebraic argument for the simplicity of the roots of the Misiurewicz polynomials of $z^p+c$ when $p\neq 2$; compare \cite{HutzTowsley}. At the tips of $M_{p,q}$ the congruence can be checked directly: there $s\,w'(a)=(s-r)(1-\vartheta)$, by the computation which follows \eqref{eq:tipconst}.

\begin{remark}\label{rem:primes}
The proof can be read prime by prime. Suppose that $w'(a)=0$, so that $r\eta=s^{\ell+n-1}(\vartheta-1)$ for some $\eta\in\Zbar$, and let $\varpi$ be a prime number which divides $r$. If $1-\vartheta$ were a unit, or if it divided a prime number other than $\varpi$, then, since $s$ is coprime to $\varpi$, by B\'ezout's identity $1$ would be a multiple of $\varpi$ in $\Zbar$, which is absurd. By Corollary~\ref{cor:units} the order of $\vartheta$ is therefore a power of $\varpi$, for every prime divisor $\varpi$ of $r$; in particular $r$ is a power of a single prime number, and the computation in the proof of Lemma~\ref{lem:divis} then leaves $r=2$, $\vartheta=-1$ as the only possibility. When $p$ and $q$ are coprime, so that $r=p$ and $\vartheta$ is a $p$-th root of unity, this is an argument at the primes above $p$.
\end{remark}

\section{Proof of Theorems~\ref{thm:C} and~\ref{thm:D}: the exponent \texorpdfstring{$p/q=2$}{p/q=2}}\label{sec:two}

Throughout this section $p=2q$, so that $r=2$, $s=1$ and $\nu=1$. For $M\ge 1$ we denote by $\mu_M$ the group of the $M$-th roots of unity, in $\C$ or in the field $\Qtwobar$ introduced below, according to the context. The equation \eqref{eq:family} reads $(w-c)^q=(z^2)^q$, so that the images of $z$ under $\f_c$ are the points $c+\sigma z^2$ with $\sigma\in\mu_q$. Let $a$ be a Misiurewicz point of type $(\ell,n)$, with critical orbit $0,z_0=a,z_1,\dots$. We call the sequence
\[
\sigma_j=\frac{z_{j+1}-a}{z_j^2}\in\mu_q\qquad(j\ge 0)
\]
the \emph{itinerary} of $a$; thus
\begin{equation}\label{eq:itinerary}
z_{j+1}=\sigma_jz_j^2+a\qquad(j\ge 0).
\end{equation}
By Theorem~\ref{thm:B}(1) the number $a$ is an algebraic integer; its \emph{norm} is the product of the roots of its minimal polynomial over $\Q$, an integer.

\begin{proposition}\label{prop:two}
Let $p=2q$, and let $a$ be a Misiurewicz point of the family \eqref{eq:family}, of type $(\ell,n)$, with critical orbit $(z_j)$ and itinerary $(\sigma_j)_{j\ge 0}$. The transversality condition holds at $a$ in each of the following cases:
\begin{enumerate}[label=\textup{(\arabic*)}]
\item $z_{\ell+n-1}\neq-z_{\ell-1}$, that is, $\vartheta_a\neq-1$;
\item $\ell=1$;
\item the norm of $a$ is even;
\item $\ell\ge 2$ and the order of $\sigma_{\ell-2}/\sigma_{\ell+n-2}$ is a power of $2$;
\item for every $0\le j\le\ell+n-2$, the order of $\sigma_j/\sigma_0$ is not divisible by $4$.
\end{enumerate}
\end{proposition}

We say that the itinerary of $a$ is \emph{tame} if condition (5) holds, and \emph{wild} otherwise. If $4\nmid q$ every itinerary is tame, and if $q$ is a power of $2$ condition (4) always holds when $\ell\ge 2$; thus Proposition~\ref{prop:two} contains the cases (b) and (c) of Theorem~\ref{thm:C}. Case (1) is Proposition~\ref{prop:general}. Cases (2), (3) and (4) are proved in Section~\ref{subsec:reduction} by reduction modulo a prime above $2$; condition (3) means that $a$ belongs to such a prime. Case (5) is proved in Section~\ref{subsec:tame} by a different argument, which combines Hensel's lemma with Kronecker's theorem. 

\subsection{The polynomials \texorpdfstring{$F_j$}{Fj}}
Let $\Lambda=\Z[\mu_q]\subset\Zbar$ be the ring generated by the $q$-th roots of unity, and let $K=\Q(a,\mu_q)\subset\C$, a number field which contains all the $z_j$.

\begin{lemma}\label{lem:poly}
With the notation above, the following hold.
\begin{enumerate}[label=\textup{(\arabic*)}]
\item The germs $F_j$ of Lemma~\ref{lem:germs} are the polynomials in $\Lambda[c]$ defined by $F_0(c)=c$ and $F_{j+1}(c)=\sigma_jF_j(c)^2+c$. The polynomial $F_j$ has degree $2^j$, and its leading coefficient is a root of unity.
\item For every $j\ge 0$ we have $F_j'\in 1+2\Lambda[c]$ and $F_j''\in 2\Lambda[c]$.
\item For every $j\ge 0$ we have $D_{j+1}=1+2\sigma_jz_jD_j$, $D_j\in\Zbar$ and $D_j\equiv 1\pmod 2$.
\end{enumerate}
\end{lemma}

\begin{proof}
(1) The polynomials defined by the recursion satisfy $F_j(a)=z_j$ by \eqref{eq:itinerary} and $(F_{j+1}(c)-c)^q=\sigma_j^qF_j(c)^{2q}=F_j(c)^p$, so they are the germs of Lemma~\ref{lem:germs} by uniqueness. The assertion on the degree and the leading coefficient follows by induction. (2) We have $F_0'=1$, $F_0''=0$ and, for $j\ge 0$, $F_{j+1}'=1+2\sigma_jF_jF_j'$ and $F_{j+1}''=2\sigma_j\bigl((F_j')^2+F_jF_j''\bigr)$. (3) follows from (2) evaluated at $c=a\in\Zbar$.
\end{proof}

By Proposition~\ref{prop:general} and Proposition~\ref{prop:forms}, the transversality condition holds at $a$ unless $\vartheta_a=-1$. From now on we assume that
\begin{equation}\label{eq:minus}
z_{\ell+n-1}=-z_{\ell-1},
\end{equation}
so that $w(c)=F_{\ell+n-1}(c)+F_{\ell-1}(c)$, and we have to prove that $w'(a)\neq 0$. By Lemma~\ref{lem:poly}, $w'\in 2\Lambda[c]$: the congruence \eqref{eq:congruence} carries no information, and the quantity to study is $\frac12w'(a)$, which is an algebraic integer. If $\ell=1$, then $w=F_n+F_0$ and
\begin{equation}\label{eq:halfw1}
\tfrac12\,w'(a)=\tfrac12\,(D_n+1)=1+\sigma_{n-1}\,z_{n-1}\,D_{n-1}.
\end{equation}
For $\ell\ge 2$ we set
\begin{equation}\label{eq:alphabeta}
\alpha=\sigma_{\ell+n-2},\qquad\beta=\sigma_{\ell-2},\qquad x_\alpha=z_{\ell+n-2},\qquad x_\beta=z_{\ell-2}.
\end{equation}
By \eqref{eq:itinerary}, $z_{\ell+n-1}=\alpha x_\alpha^2+a$ and $z_{\ell-1}=\beta x_\beta^2+a$, so that \eqref{eq:minus} is equivalent to each of the identities
\begin{equation}\label{eq:rel}
\alpha x_\alpha^2+\beta x_\beta^2=-2a,\qquad\beta x_\beta^2-\alpha x_\alpha^2=2z_{\ell-1}.
\end{equation}
Moreover, by Lemma~\ref{lem:poly}(3),
\begin{equation}\label{eq:halfw}
\tfrac12\,w'(a)=\tfrac12\,(D_{\ell+n-1}+D_{\ell-1})=1+\alpha\,x_\alpha D_{\ell+n-2}+\beta\,x_\beta D_{\ell-2}.
\end{equation}

\subsection{Reduction modulo a prime above \texorpdfstring{$2$}{2}}\label{subsec:reduction}
Let $\Qtwobar$ be an algebraic closure of the field $\Qtwo$ of $2$-adic numbers and let $v\colon\Qtwobar\to\Q\cup\{\infty\}$ be the unique valuation of $\Qtwobar$ which extends the $2$-adic valuation of $\Qtwo$, normalized by $v(2)=1$ \cite[Chapter~II, \S4]{Neukirch}. Let
\[
\cO=\{x\in\Qtwobar:v(x)\ge 0\},\qquad\fm=\{x\in\Qtwobar:v(x)>0\};
\]
$\cO$ is a valuation ring of $\Qtwobar$ with maximal ideal $\fm$, and the residue field $\cO/\fm$ is an algebraic closure of $\F_2$. For $x,y\in\cO$ and a rational number $t>0$ we write $x\equiv y\pmod{2^t}$ if $v(x-y)\ge t$, and $x\equiv y\pmod\fm$ if $v(x-y)>0$. Every element of $\Qtwobar$ which is a root of a monic polynomial with coefficients in $\cO$ belongs to $\cO$; in particular roots of unity and, more generally, the images of algebraic integers under field embeddings into $\Qtwobar$ belong to $\cO$.

In the proofs below we use field embeddings $\iota\colon K\to\Qtwobar$, which exist because $\Qtwobar$ is algebraically closed with characteristic $0$. These embeddings map $\Zbar\cap K$ into $\cO$ and roots of unity to roots of unity of the same order. The elements $x$ of the ring of integers of $K$ such that $v(\iota(x))>0$ form a prime ideal which contains $2$. Moreover every prime ideal of this ring which contains $2$ is obtained in this way \cite[Chapter~II, \S8]{Neukirch}. Thus a congruence modulo $\fm$, read through $\iota$, is a congruence modulo a prime ideal above $2$.

\begin{lemma}\label{lem:rootsmod}
Let $\zeta\in\Qtwobar$ be a root of unity. Then $v(1-\zeta)>0$ if and only if the order of $\zeta$ is a power of $2$. Consequently, if $\alpha,\beta\in\Qtwobar$ are roots of unity, then $v(\alpha-\beta)>0$ if and only if $v(\alpha+\beta)>0$, if and only if the order of $\beta/\alpha$ is a power of $2$.
\end{lemma}

\begin{proof}
If $\zeta=1$ there is nothing to prove. If $\zeta^{2^t}=1$ with $t\ge 1$, then, the binomial coefficients $\binom{2^t}{i}$ with $0<i<2^t$ being even, $(1-\zeta)^{2^t}\equiv 1+\zeta^{2^t}=2\equiv 0\pmod 2$, so $v(1-\zeta)\ge 2^{-t}>0$. Conversely, suppose that the order of $\zeta$ is $2^tm$ with $m\ge 3$ odd. Then $\eta=\zeta^{2^t}$ has order $m$ and $1-\eta=(1-\zeta)(1+\zeta+\dots+\zeta^{2^t-1})$, so $v(1-\eta)\ge v(1-\zeta)$. Evaluating $(X^m-1)/(X-1)=\prod_{j=1}^{m-1}(X-\eta^j)$ at $X=1$ gives $\prod_{j=1}^{m-1}(1-\eta^j)=m$. All the factors lie in $\cO$ and $v(m)=0$, hence $v(1-\eta)=0$ and therefore $v(1-\zeta)=0$. The last assertion follows from $\alpha\mp\beta=\alpha(1\mp\beta/\alpha)$, because the order of $-\beta/\alpha$ is a power of $2$ if and only if the order of $\beta/\alpha$ is.
\end{proof}

\begin{proposition}\label{prop:l1}
Assume \eqref{eq:minus} and $\ell=1$. Then $w'(a)\neq 0$.
\end{proposition}

\begin{proof}
Here \eqref{eq:minus} reads $z_n=-a$, that is, $\sigma_{n-1}z_{n-1}^2=-2a$ by \eqref{eq:itinerary}. Fix an embedding $\iota\colon K\to\Qtwobar$ and identify $K$ with $\iota(K)$. Then $2v(z_{n-1})=1+v(a)\ge 1$, so $v(z_{n-1})>0$, and $v(\sigma_{n-1}z_{n-1}D_{n-1})>0$ because $D_{n-1}\in\cO$. By \eqref{eq:halfw1}, $v(\frac12w'(a))=0$, and $w'(a)\neq 0$.
\end{proof}

\begin{proposition}\label{prop:norm}
Assume \eqref{eq:minus}, and suppose that $v(\iota(a))>0$ for some field embedding $\iota\colon K\to\Qtwobar$. Then $w'(a)\neq 0$. Such an embedding exists if and only if the norm of $a$ is even.
\end{proposition}

\begin{proof}
Identify $K$ with $\iota(K)$. By \eqref{eq:itinerary} and induction, $v(z_j)>0$ for every $j\ge 0$. If $\ell=1$ the claim is Proposition~\ref{prop:l1}. If $\ell\ge 2$, then $v(x_\alpha)>0$ and $v(x_\beta)>0$, and \eqref{eq:halfw} shows that $v(\frac12w'(a)-1)>0$, because $D_{\ell+n-2}$ and $D_{\ell-2}$ belong to $\cO$. Hence $v(\frac12w'(a))=0$ and $w'(a)\neq 0$.

Let $g\in\Z[X]$ be the minimal polynomial of $a$ over $\Q$, and let $a_1,\dots,a_\delta$ be its roots in $\Qtwobar$, which belong to $\cO$. Their product is the norm $N$ of $a$, so that $v(N)=v(a_1)+\dots+v(a_\delta)$. The numbers $\iota(a)$, for the embeddings $\iota\colon K\to\Qtwobar$, are exactly the $a_i$, because the embedding of $\Q(a)$ into $\Qtwobar$ which sends $a$ to $a_i$ extends to $K$. Hence $v(\iota(a))>0$ for some $\iota$ if and only if $v(N)>0$, that is, if and only if $N$ is even.
\end{proof}

\begin{proposition}\label{prop:power2}
Assume \eqref{eq:minus}, $\ell\ge 2$ and that the order of $\beta/\alpha$ is a power of $2$. Then $w'(a)\neq 0$.
\end{proposition}

\begin{proof}
Fix an embedding $K\to\Qtwobar$ and identify $K$ with its image. By Lemma~\ref{lem:rootsmod}, $v(\alpha-\beta)>0$. By \eqref{eq:rel},
\[
\alpha(x_\alpha+x_\beta)^2=\alpha x_\alpha^2+\beta x_\beta^2+2\alpha x_\alpha x_\beta+(\alpha-\beta)x_\beta^2=-2a+2\alpha x_\alpha x_\beta+(\alpha-\beta)x_\beta^2,
\]
hence $v\bigl((x_\alpha+x_\beta)^2\bigr)>0$ and $v(x_\alpha+x_\beta)>0$. By \eqref{eq:halfw},
\[
\tfrac12\,w'(a)-1=\alpha(x_\alpha+x_\beta)+(\beta-\alpha)x_\beta+\alpha x_\alpha(D_{\ell+n-2}-1)+\beta x_\beta(D_{\ell-2}-1),
\]
and the four terms on the right have positive valuation, the last two because $D_j-1\in 2\Zbar$ (Lemma~\ref{lem:poly}). Therefore $v(\frac12w'(a))=0$ and $w'(a)\neq 0$.
\end{proof}

Propositions~\ref{prop:l1}, \ref{prop:norm} and~\ref{prop:power2} cover the quadratic family, for which $\alpha=\beta=1$, and the pair $(p,q)=(4,2)$, for which $\alpha=\pm\beta$. What they leave out is the situation in which $\ell\ge 2$, the parameter $a$ is a unit at every place above $2$, and the order of $\beta/\alpha$ is not a power of $2$, so that $\alpha+\beta$ is a unit at every place above $2$ as well.
\subsection{Tame itineraries}\label{subsec:tame}
We now turn to case (5) of Proposition~\ref{prop:two}. Besides the notation of Section~\ref{subsec:reduction} we shall use the following two standard facts.
\begin{enumerate}[label=\textup{(V\arabic*)}]
\item \emph{Unramified cyclotomic extensions} \cite[Chapter~II, \S7]{Neukirch}, \cite[Chapter~IV, \S4]{Serre}. If $M\ge 1$ is odd, then $L=\Qtwo(\mu_M)\subset\Qtwobar$ is a finite unramified extension of $\Qtwo$: it is complete with respect to $v$ and $v(L^\times)=\Z$.
\item \emph{Hensel's lemma} \cite[Chapter~II, \S4]{Neukirch}. Let $L\subset\Qtwobar$ be a finite extension of $\Qtwo$, let $\cO_L=L\cap\cO$ and let $g\in\cO_L[X]$. If $b_0\in\cO_L$ satisfies $v(g(b_0))>0$ and $v(g'(b_0))=0$, then there is $b\in\cO_L$ such that $g(b)=0$ and $v(b-b_0)>0$.
\end{enumerate}

\begin{lemma}\label{lem:hensel}
Let $M\ge 1$ be odd, $L=\Qtwo(\mu_M)$ and $g\in\cO_L[X]$. Let $b\in\cO$ be such that $g(b)=0$ and $v(g'(b))=0$. Then there is an odd multiple $M'$ of $M$ such that $b\in\Qtwo(\mu_{M'})$. In particular $v(x)\in\Z$ for every nonzero $x\in\Z[\mu_M][b]$.
\end{lemma}

\begin{proof}
The image $\bar b$ of $b$ in $\cO/\fm$ is algebraic over $\F_2$, hence $\bar b^{\,2^f}=\bar b$ for some $f\ge 1$. Let $M'=M(2^f-1)$ and $L'=\Qtwo(\mu_{M'})\supset L$. By Lemma~\ref{lem:rootsmod} the $2^f-1$ elements of $\mu_{2^f-1}\subset\cO_{L'}$ are pairwise incongruent modulo $\fm$; their images in $\cO/\fm$ are therefore the $2^f-1$ roots of $X^{2^f-1}-1$. Hence there is $b_0\in\mu_{2^f-1}\cup\{0\}\subset\cO_{L'}$ with $b_0\equiv b\pmod\fm$. Since $g$ has coefficients in $\cO$, we get $v(g(b_0))>0$ and $v(g'(b_0))=0$. By (V1) and (V2) there is $b^*\in\cO_{L'}$ with $g(b^*)=0$ and $v(b^*-b)>0$. Now $g(X)-g(Y)-g'(Y)(X-Y)=(X-Y)^2h(X,Y)$ for some polynomial $h$ with coefficients in $\cO_{L'}$, so that
\[
0=g(b)-g(b^*)=(b-b^*)\bigl(g'(b^*)+(b-b^*)\,h(b,b^*)\bigr).
\]
As $v(g'(b^*))=v(g'(b))=0$ and $v\bigl((b-b^*)h(b,b^*)\bigr)>0$, the second factor is nonzero; hence $b=b^*\in L'$. The last assertion follows from (V1) applied to $M'$.
\end{proof}

\begin{lemma}\label{lem:div2}
Let $K\subset\C$ be a number field and let $x\in K$ be an algebraic integer. If $v(\iota(x))\ge 1$ for every field embedding $\iota\colon K\to\Qtwobar$, then $x/2$ is an algebraic integer.
\end{lemma}

\begin{proof}
Let $g(X)=X^\delta+b_1X^{\delta-1}+\dots+b_\delta$ be the minimal polynomial of $x$ over $\Q$; by (A4), $b_i\in\Z$. Let $x_1,\dots,x_\delta$ be the roots of $g$ in $\Qtwobar$. For each $i$ the embedding $\Q(x)\to\Qtwobar$ which sends $x$ to $x_i$ extends to an embedding $\iota\colon K\to\Qtwobar$, because $\Qtwobar$ is algebraically closed; thus $v(x_i)\ge 1$. Since $\pm b_i$ is the $i$-th elementary symmetric polynomial in $x_1,\dots,x_\delta$, we obtain $v(b_i)\ge i$, that is, $2^i$ divides $b_i$ in $\Z$. Hence $x/2$ is a root of the monic polynomial $X^\delta+(b_1/2)X^{\delta-1}+\dots+b_\delta/2^\delta\in\Z[X]$.
\end{proof}

\begin{lemma}[Kronecker \cite{Kronecker}]\label{lem:kronecker}
Let $K\subset\C$ be a number field and let $\theta\in K$ be a nonzero algebraic integer such that $|\jmath(\theta)|\le 1$ for every field embedding $\jmath\colon K\to\C$. Then $\theta$ is a root of unity.
\end{lemma}

\begin{proof}
Let $\theta_1,\dots,\theta_\delta$ be the roots of the minimal polynomial of $\theta$ over $\Q$; each of them is of the form $\jmath(\theta)$, so $|\theta_i|\le 1$. For $m\ge 1$ the polynomial $g_m(X)=\prod_{i=1}^\delta(X-\theta_i^m)$ has coefficients which are symmetric polynomials with integer coefficients in $\theta_1,\dots,\theta_\delta$, hence rational numbers and algebraic integers, hence integers by (A3). The coefficient of $X^{\delta-i}$ in $g_m$ has absolute value at most $\binom\delta i$. Therefore the set $\{g_m:m\ge 1\}$ is finite, and so is the set of the roots of these polynomials. Hence $\theta^{m_1}=\theta^{m_2}$ for some $1\le m_1<m_2$, and $\theta^{m_2-m_1}=1$ because $\theta\neq 0$.
\end{proof}

\begin{lemma}[Scaling]\label{lem:scaling}
Let $\varsigma\in\mu_q$. Then $\varsigma a$ is a Misiurewicz point with critical orbit $0,\varsigma z_0,\varsigma z_1,\dots$, of the same type $(\ell,n)$, and with itinerary $(\sigma_j/\varsigma)_{j\ge 0}$. The corresponding polynomials are $\widetilde F_j(c)=\varsigma F_j(c/\varsigma)$; in particular $\widetilde F_{\ell+n-1}+\widetilde F_{\ell-1}$ has derivative $w'(a)$ at $\varsigma a$.
\end{lemma}

\begin{proof}
Since $\varsigma^q=1$, we have $(\varsigma w-\varsigma a)^q=(w-a)^q$ and $(\varsigma z)^{2q}=z^{2q}$. Hence $w$ is an image of $z$ under $\f_a$ if and only if $\varsigma w$ is an image of $\varsigma z$ under $\f_{\varsigma a}$. Thus multiplication by $\varsigma$ is a bijection between the forward orbits of the critical point under $\f_a$ and under $\f_{\varsigma a}$ which preserves boundedness and (pre)periodicity. This gives the first assertion, and the formula for the itinerary follows from $\varsigma z_{j+1}=(\sigma_j/\varsigma)(\varsigma z_j)^2+\varsigma a$. The polynomials $\varsigma F_j(c/\varsigma)$ satisfy the recursion of Lemma~\ref{lem:poly}(1) for the itinerary $(\sigma_j/\varsigma)$, and the derivative of $c\mapsto\varsigma F_j(c/\varsigma)$ at $c=\varsigma a$ is $F_j'(a)$.
\end{proof}

\begin{lemma}[Bounded orbits]\label{lem:bounded}
Let $p=2q$, let $c\in\C$ and let $z_0=c,z_1,z_2,\dots$ be a bounded forward orbit of the critical value under $\f_c$. Then:
\begin{enumerate}[label=\textup{(\arabic*)}]
\item $|c|\le 2$ and $|z_j|\le 2$ for all $j\ge 0$;
\item if $|z_j|=2$ for some $j\ge 0$, then $z_i=-c$ for all $i\ge 1$.
\end{enumerate}
\end{lemma}

\begin{proof}
Write $z_{j+1}=c+\sigma_jz_j^2$ with $|\sigma_j|=1$ for $j\ge 0$.

(1) Since $\nu=1$, Corollary~\ref{cor:compact} gives $|c|\le 2$. By Lemma~\ref{lem:escape} the orbit lies in the escape disk, whose radius $R_c$ is the positive solution of $t^2=t+|c|$, and $R_c\le 2$ because $2^2\ge 2+|c|$.

(2) Suppose that $|z_j|=2$ with $j\ge 0$. By (1), $2\ge|z_{j+1}|\ge|z_j|^2-|c|=4-|c|\ge 2$, so $|c|=2$. We now show that if $z_i\in\{c,-c\}$ for some $i\ge 0$, then $z_{i+1}=-c$; since $z_0=c$, this proves (2) by induction. Indeed, $z_{i+1}=c\,(1+\sigma_ic)$ and $|z_{i+1}|\le 2=|c|$ give $|1+\sigma_ic|\le 1$. As $|\sigma_ic|=2$, the triangle inequality gives $|1+\sigma_ic|\ge 1$, with equality only if $\sigma_ic=-2$. Hence $\sigma_ic=-2$ and $z_{i+1}=-c$.
\end{proof}

For $\ell\ge 2$ let $\Lambda_0=\Z[\sigma_0,\dots,\sigma_{\ell+n-2}]\subset\Lambda$ and consider the polynomial
\begin{equation}\label{eq:G}
G(c)=1+\alpha\,F_{\ell+n-2}(c)\,F_{\ell+n-2}'(c)+\beta\,F_{\ell-2}(c)\,F_{\ell-2}'(c)\in\Lambda_0[c].
\end{equation}
Then $w'=F_{\ell+n-1}'+F_{\ell-1}'=2\,G$, and by Lemma~\ref{lem:poly}(2)
\begin{equation}\label{eq:Gprime}
G'=\alpha\bigl((F_{\ell+n-2}')^2+F_{\ell+n-2}F_{\ell+n-2}''\bigr)+\beta\bigl((F_{\ell-2}')^2+F_{\ell-2}F_{\ell-2}''\bigr)\in(\alpha+\beta)+2\Lambda[c].
\end{equation}

\begin{lemma}[Local divisibility]\label{lem:local}
Assume \eqref{eq:minus} and $\ell\ge 2$. Suppose that there is an odd integer $q'\ge 1$ such that $\sigma_j^{2q'}=1$ for $0\le j\le\ell+n-2$, that the order of $\beta/\alpha$ is not a power of $2$, and that $w'(a)=0$. Then $v(\iota(z_{\ell-1}))\ge 1$ for every field embedding $\iota\colon K\to\Qtwobar$.
\end{lemma}

\begin{proof}
Fix $\iota$ and identify $K$ with $\iota(K)\subset\Qtwobar$. Thus $a,z_j,D_j\in\cO$ and $\sigma_j\in\mu_{2q'}$ for $0\le j\le\ell+n-2$.

\emph{Step 1: $a$ is unramified.} Let $L=\Qtwo(\mu_{q'})$. Since $\mu_{2q'}=\{\pm\zeta:\zeta\in\mu_{q'}\}\subset L$, we have $\Lambda_0\subset\cO_L$ and $G\in\cO_L[c]$. By assumption $G(a)=\frac12w'(a)=0$, and by \eqref{eq:Gprime} $G'(a)\equiv\alpha+\beta\pmod 2$. As the order of $\beta/\alpha$ is not a power of $2$, Lemma~\ref{lem:rootsmod} gives $v(\alpha+\beta)=0$, hence $v(G'(a))=0$. By Lemma~\ref{lem:hensel} applied to $g=G$ and $b=a$,
\begin{equation}\label{eq:integral}
v(x)\in\Z\qquad\text{for every nonzero }x\in\Z[\mu_{q'}][a].
\end{equation}
Note that $z_j\in\Z[\mu_{q'}][a]$ for $0\le j\le\ell+n-1$ by \eqref{eq:itinerary}.

\emph{Step 2: squares.} Write $\alpha=\epsilon_\alpha\alpha'$ and $\beta=\epsilon_\beta\beta'$ with $\epsilon_\alpha,\epsilon_\beta\in\{1,-1\}$ and $\alpha',\beta'\in\mu_{q'}$. Since $q'$ is odd, $\alpha_1=\alpha'^{\,(q'+1)/2}$ and $\beta_1=\beta'^{\,(q'+1)/2}$ are elements of $\mu_{q'}$ with $\alpha_1^2=\alpha'$ and $\beta_1^2=\beta'$. Put
\[
y_\alpha=\alpha_1x_\alpha,\qquad y_\beta=\beta_1x_\beta\qquad(y_\alpha,y_\beta\in\Z[\mu_{q'}][a]).
\]
Then \eqref{eq:rel} becomes
\begin{equation}\label{eq:squares}
\epsilon_\alpha y_\alpha^2+\epsilon_\beta y_\beta^2=-2a,\qquad\epsilon_\beta y_\beta^2-\epsilon_\alpha y_\alpha^2=2z_{\ell-1}.
\end{equation}
We claim that
\begin{equation}\label{eq:mod4}
y_\alpha^2\equiv y_\beta^2\pmod 4.
\end{equation}
Indeed, by the first identity in \eqref{eq:squares}, $y_\alpha^2=-2\epsilon_\alpha a-\epsilon_\alpha\epsilon_\beta y_\beta^2$, hence
\[
(y_\alpha-y_\beta)^2=y_\alpha^2+y_\beta^2-2y_\alpha y_\beta=-2\epsilon_\alpha a+(1-\epsilon_\alpha\epsilon_\beta)\,y_\beta^2-2y_\alpha y_\beta,
\]
and $1-\epsilon_\alpha\epsilon_\beta\in\{0,2\}$. Thus $v\bigl((y_\alpha-y_\beta)^2\bigr)\ge 1$, that is, $v(y_\alpha-y_\beta)\ge\frac12$, and therefore $v(y_\alpha-y_\beta)\ge 1$ by \eqref{eq:integral}. Consequently $y_\alpha^2-y_\beta^2=(y_\alpha-y_\beta)\bigl((y_\alpha-y_\beta)+2y_\beta\bigr)$ has valuation at least $2$, which is \eqref{eq:mod4}.

\emph{Step 3: conclusion.} If $\epsilon_\alpha=\epsilon_\beta$, the second identity in \eqref{eq:squares} and \eqref{eq:mod4} give $v(2z_{\ell-1})=v(y_\beta^2-y_\alpha^2)\ge 2$, that is, $v(z_{\ell-1})\ge 1$, as claimed. Suppose finally that $\epsilon_\alpha=-\epsilon_\beta$. Then the first identity in \eqref{eq:squares} and \eqref{eq:mod4} give $v(2a)=v(y_\alpha^2-y_\beta^2)\ge 2$, that is, $v(a)\ge 1$. By Proposition~\ref{prop:norm} this contradicts $w'(a)=0$. Hence this case does not occur.
\end{proof}

\begin{proposition}\label{prop:tame}
Assume \eqref{eq:minus}, $\ell\ge 2$, and that for every $0\le j\le\ell+n-2$ the order of $\sigma_j/\sigma_0$ is not divisible by $4$. Then $w'(a)\neq 0$.
\end{proposition}

\begin{proof}
By Lemma~\ref{lem:scaling} applied with $\varsigma=\sigma_0$ we may replace $a$ by $\sigma_0a$; this does not change $\ell$, $n$, the relation \eqref{eq:minus}, the ratios $\sigma_i/\sigma_j$ or the value of $w'(a)$. Hence we may assume that $\sigma_0=1$. Let $q'$ be the largest odd divisor of $q$. For $0\le j\le\ell+n-2$ the order of $\sigma_j$ divides $q$ and is not divisible by $4$, hence it divides $2q'$, that is, $\sigma_j^{2q'}=1$.

If the order of $\beta/\alpha$ is a power of $2$, the claim is Proposition~\ref{prop:power2}. Suppose that it is not, and assume by contradiction that $w'(a)=0$. By Lemma~\ref{lem:local} and Lemma~\ref{lem:div2}, recalling that $z_{\ell-1}\in\Zbar\cap K$,
\[
\theta=\tfrac12\,z_{\ell-1}
\]
is an algebraic integer. Let $\jmath\colon K\to\C$ be a field embedding. Applying $\jmath$ to the critical orbit we see that $(\jmath(z_j))_{j\ge 0}$ is a forward orbit of the critical value under $\f_{\jmath(a)}$; it takes finitely many values, hence it is bounded, and Lemma~\ref{lem:bounded}(1) yields $|\jmath(z_{\ell-1})|\le 2$, that is, $|\jmath(\theta)|\le 1$. Moreover $\theta\neq 0$ by Lemma~\ref{lem:basic}(1). By Kronecker's theorem (Lemma~\ref{lem:kronecker}), $\theta$ is a root of unity, so $|z_{\ell-1}|=2$. Lemma~\ref{lem:bounded}(2), applied to the critical orbit, gives $z_i=-a$ for all $i\ge 1$; since $\ell-1\ge 1$, in particular $z_{\ell+n-1}=z_{\ell-1}$. This contradicts Lemma~\ref{lem:basic}(3). Therefore $w'(a)\neq 0$.
\end{proof}

\subsection{Proofs of Proposition~\ref{prop:two} and of Theorems~\ref{thm:C} and~\ref{thm:D}}

\begin{proof}[Proof of Proposition~\ref{prop:two}]
By Proposition~\ref{prop:forms} we have to show that $w'(a)\neq 0$. In case (1) the claim follows from Proposition~\ref{prop:general}. In the remaining cases we may assume \eqref{eq:minus}. Then case (2) is Proposition~\ref{prop:l1}, case (3) is Proposition~\ref{prop:norm}, case (4) is Proposition~\ref{prop:power2}, and case (5) follows from Proposition~\ref{prop:l1} if $\ell=1$ and from Proposition~\ref{prop:tame} if $\ell\ge 2$.
\end{proof}

\begin{proof}[Proof of Theorem~\ref{thm:C}]
Part (a) is Proposition~\ref{prop:general}. Let $p=2q$ and let $a$ be a Misiurewicz point. If $q$ is not divisible by $4$, then no element of $\mu_q$ has order divisible by $4$, so condition (5) of Proposition~\ref{prop:two} holds. If $q$ is a power of $2$, then every element of $\mu_q$ has order a power of $2$, so one of the conditions (2), (4) of Proposition~\ref{prop:two} holds, according to whether $\ell=1$ or $\ell\ge 2$. In both cases the transversality condition holds at $a$.
\end{proof}

\begin{proof}[Proof of Theorem~\ref{thm:D}]
Let $q$ be an integer such that all the $\sigma_j$ belong to $\mu_q$, let $\Lambda=\Z[\mu_q]$ and $K=\Q(a,\mu_q)$, and put $z_j=F_j(a)$ for $0\le j\le m$, so that $z_0=a$, $z_{j+1}=\sigma_jz_j^2+a$ and $z_m=-z_i\neq 0$. The polynomial $F_m+F_i\in\Lambda[c]$ has degree $2^m$, and its leading coefficient is a root of unity; hence $a$ is integral over $\Lambda$, so that $a\in\Zbar$ and $z_j\in\Zbar\cap K$ for all $j$. Write $\ell=i+1$ and $n=m-i$, so that $\ell\ge 1$, $n\ge 1$, the hypothesis is the relation \eqref{eq:minus}, and $F_m+F_i$ is the polynomial $w$. Assertions (2) and (3) of Lemma~\ref{lem:poly}, the identities \eqref{eq:halfw1}, \eqref{eq:rel} and \eqref{eq:halfw}, and Lemma~\ref{lem:scaling} for the polynomials $F_j$ hold for every finite sequence of roots of unity, with the same proofs.

If $i=0$, then $a=F_0(a)\neq 0$, and the proof of Proposition~\ref{prop:l1} applies. If $i\ge 1$ and the order of $\sigma_{i-1}/\sigma_{m-1}$ is a power of $2$, the proof of Proposition~\ref{prop:power2} applies. Suppose finally that $i\ge 1$, that the order of $\beta/\alpha=\sigma_{i-1}/\sigma_{m-1}$ is not a power of $2$, and that no ratio $\sigma_j/\sigma_0$ with $0\le j\le m-1$ has order divisible by $4$. Replacing the sequence $(\sigma_j)$ by $(\sigma_j/\sigma_0)$ and $a$ by $\sigma_0a$, we may assume that $\sigma_0=1$, so that $\sigma_j^{2q'}=1$ for $0\le j\le m-1$, where $q'$ is the largest odd divisor of $q$. Assume by contradiction that $w'(a)=0$. The proofs of Proposition~\ref{prop:norm} and of Lemma~\ref{lem:local} use only the relations just listed and the integrality of the $z_j$; they show that $v(\iota(z_i))\ge 1$ for every embedding $\iota\colon K\to\Qtwobar$, so that $\theta=\frac12z_i$ is an algebraic integer by Lemma~\ref{lem:div2}, and $\theta\neq 0$. Since $\sigma_iz_m^2+a=\sigma_iz_i^2+a=z_{i+1}$, the sequence
\[
z_0,\ z_1,\ \dots,\ z_m,\ z_{i+1},\ \dots,\ z_m,\ z_{i+1},\ \dots
\]
is a forward orbit of the critical value $a$ under the correspondence $\f_a$ with $p=2q$, and it takes finitely many values. The same holds for its image under any field embedding $\jmath\colon K\to\C$, with $\jmath(a)$ in place of $a$, so that $|\jmath(\theta)|\le 1$ by Lemma~\ref{lem:bounded}(1). By Lemma~\ref{lem:kronecker}, $\theta$ is a root of unity, so $|z_i|=2$, and Lemma~\ref{lem:bounded}(2) shows that all the points of the orbit other than $z_0$ are equal to $-a$. As $i\ge 1$, this gives $z_m=z_i$, which contradicts $z_m=-z_i\neq 0$.
\end{proof}

For instance, when all the $\sigma_j$ are equal to $\pm1$, Theorem~\ref{thm:D} shows that all the roots of the polynomials of Figure~\ref{fig:preperiodic} with $\vartheta=-1$ at which $F_i$ does not vanish are simple, whether or not they are Misiurewicz points. The proof of Proposition~\ref{prop:norm} shows, moreover, that the conclusion of Theorem~\ref{thm:D} holds for every finite sequence of roots of unity when the norm of $a$ is even.

\begin{corollary}\label{cor:type21}
Let $p=2q$. Then the transversality condition holds at every Misiurewicz point of type $(2,1)$, for every $q\ge 1$.
\end{corollary}

\begin{proof}
By Proposition~\ref{prop:general} we may assume \eqref{eq:minus}, and by Lemma~\ref{lem:scaling} that $\sigma_0=1$; put $\sigma=\sigma_1$. By Lemma~\ref{lem:poly}, $a$ is a root of $w=F_2+F_1=c\,H(c)$ with $H(c)=\sigma c^3+2\sigma c^2+(\sigma+1)c+2$, and $a\neq 0$. The discriminant of the cubic polynomial $H$ is $4\sigma(\sigma^2-11\sigma-1)$, so $H$ has a multiple root only if $\sigma^2-11\sigma-1=0$, which is impossible for a root of unity $\sigma$, because the roots of $X^2-11X-1$ are $\frac12(11\pm5\sqrt5)$, neither of which has modulus $1$. Hence $a$ is a simple root of $H$, and $w'(a)=a\,H'(a)\neq 0$.
\end{proof}

For $q\ge 2$, the case $\vartheta_a=-1$ of Corollary~\ref{cor:type21} is also proved in \cite[Proposition~6.3]{Mandap}, by a similar computation.

\subsection{The remaining case}\label{subsec:wild}
Let $p=2q$ where $q=2^eh$ with $e\ge 2$ and $h\ge 3$ odd, and let $a$ be a Misiurewicz point which is not covered by Proposition~\ref{prop:two}. Thus $z_{\ell+n-1}=-z_{\ell-1}$, $\ell\ge 2$, the norm of $a$ is odd, the order of $\sigma_{\ell-2}/\sigma_{\ell+n-2}$ is not a power of $2$, and the itinerary is wild: some ratio $\sigma_j/\sigma_0$ with $j\le\ell+n-2$ has order divisible by $4$. Reduction modulo the primes above $2$ is inconclusive and the proof of Lemma~\ref{lem:local} breaks down, for two related reasons. First, the ring $\Lambda_0$, which contains the coefficients of the polynomial $G$, now contains a primitive fourth root of unity $\varepsilon$, even after the normalization $\sigma_0=1$, so that the field $L$ of Step~1 has to be replaced by a ramified extension of $\Qtwo$; the conclusion \eqref{eq:integral} is no longer available. Second, in a ramified field the implication
\[
y_\alpha^2\equiv y_\beta^2\pmod 2\quad\Longrightarrow\quad y_\alpha^2\equiv y_\beta^2\pmod 4
\]
used in Step~2 fails: for $y_\beta=\varepsilon y_\alpha$ with $v(y_\alpha)=0$ we have $y_\beta^2=-y_\alpha^2\equiv y_\alpha^2\pmod 2$ but $v(y_\alpha^2-y_\beta^2)=v(2y_\alpha^2)=1$. We have not been able to replace Lemma~\ref{lem:local} by a statement strong enough to conclude in the wild case.

\subsection*{Acknowledgments}
The authors are grateful to Eduardo Tengan, whose expertise in commutative
algebra was of great help in key parts of the algebraic proofs.
C.~Siqueira thanks Daniel Smania and the Instituto de Ci\^encias
Matem\'aticas e de Computa\c{c}\~ao of the Universidade de S\~ao Paulo
(ICMC--USP) for their hospitality during his visit in 2025--2026, when part
of this work was carried out. C.~Siqueira was partially supported by
CNPq/MCTI/FNDCT (Brazil), project 406750/2021-1. This paper will be part of
the PhD thesis of G.~Morales, written at IMPA under the supervision of Luna
Lomonaco, whom he thanks for guidance and constant support. G.~Morales was
supported by CAPES (Brazil).

The authors used a generative AI tool only to improve the grammar of this
manuscript. No AI tool was used to produce the concepts, definitions, or
proofs. The authors take full responsibility for the content of this paper.

\bibliographystyle{amsplain}
\bibliography{references}

@book{AtiyahMacdonald,
  author    = {Atiyah, M. F. and Macdonald, I. G.},
  title     = {Introduction to commutative algebra},
  publisher = {Addison-Wesley Publishing Co., Reading, Mass.-London-Don Mills, Ont.},
  year      = {1969}
}

@incollection{BuffEpstein,
  author    = {Buff, Xavier and Epstein, Adam L.},
  title     = {Bifurcation measure and postcritically finite rational maps},
  booktitle = {Complex dynamics: families and friends},
  publisher = {A K Peters, Wellesley, MA},
  year      = {2009},
  pages     = {491--512}
}

@incollection{BLS,
  author    = {Bullett, Shaun and Lomonaco, Luna and Siqueira, Carlos},
  title     = {Correspondences in complex dynamics},
  booktitle = {New Trends in One-Dimensional Dynamics},
  editor    = {Pacifico, Maria Jos{\'e} and Guarino, Pablo},
  publisher = {Springer International Publishing, Cham},
  year      = {2019},
  pages     = {51--75}
}

@article{BullettPenrose,
  author  = {Bullett, Shaun and Penrose, Christopher},
  title   = {Mating quadratic maps with the modular group},
  journal = {Invent. Math.},
  volume  = {115},
  year    = {1994},
  pages   = {483--511}
}

@book{DH84,
  author    = {Douady, Adrien and Hubbard, John H.},
  title     = {{\'E}tude dynamique des polyn{\^o}mes complexes. {P}artie {I}},
  series    = {Publications Math{\'e}matiques d'Orsay},
  volume    = {84-2},
  publisher = {Universit{\'e} de Paris-Sud, D{\'e}partement de Math{\'e}matiques, Orsay},
  year      = {1984}
}

@book{DH85,
  author    = {Douady, Adrien and Hubbard, John H.},
  title     = {{\'E}tude dynamique des polyn{\^o}mes complexes. {P}artie {II}},
  series    = {Publications Math{\'e}matiques d'Orsay},
  volume    = {85-4},
  publisher = {Universit{\'e} de Paris-Sud, D{\'e}partement de Math{\'e}matiques, Orsay},
  year      = {1985},
  note      = {With the collaboration of P. Lavaurs, Tan Lei and P. Sentenac}
}

@unpublished{Epstein,
  author = {Epstein, Adam L.},
  title  = {Transversality in holomorphic dynamics},
  note   = {Preprint, available at \url{http://homepages.warwick.ac.uk/~mases/Transversality.pdf}}
}

@article{HutzTowsley,
  author  = {Hutz, Benjamin and Towsley, Adam},
  title   = {Misiurewicz points for polynomial maps and transversality},
  journal = {New York J. Math.},
  volume  = {21},
  year    = {2015},
  pages   = {297--319}
}

@article{Kronecker,
  author  = {Kronecker, L.},
  title   = {Zwei {S}{\"a}tze {\"u}ber {G}leichungen mit ganzzahligen {C}oefficienten},
  journal = {J. Reine Angew. Math.},
  volume  = {53},
  year    = {1857},
  pages   = {173--175}
}

@article{TanLei,
  author  = {Tan, Lei},
  title   = {Similarity between the {M}andelbrot set and {J}ulia sets},
  journal = {Comm. Math. Phys.},
  volume  = {134},
  year    = {1990},
  number  = {3},
  pages   = {587--617}
}

@incollection{Levin,
  author    = {Levin, Genadi},
  title     = {Perturbations of weakly expanding critical orbits},
  booktitle = {Frontiers in complex dynamics: in celebration of {J}ohn {M}ilnor's 80th birthday},
  series    = {Princeton Math. Ser.},
  volume    = {51},
  publisher = {Princeton Univ. Press, Princeton, NJ},
  year      = {2014},
  pages     = {163--196}
}

@incollection{LSvS,
  author    = {Levin, Genadi and Shen, Weixiao and van Strien, Sebastian},
  title     = {Transversality for critical relations of families of rational maps: an elementary proof},
  booktitle = {New trends in one-dimensional dynamics},
  series    = {Springer Proc. Math. Stat.},
  volume    = {285},
  publisher = {Springer, Cham},
  year      = {2019},
  pages     = {201--220}
}

@unpublished{Mandap,
  author = {Mandap, Marco C.},
  title  = {A proof of {S}iqueira's transversality conjecture for coprime exponents},
  note   = {Preprint, \url{https://arxiv.org/abs/2612.14856}},
  year   = {2026}
}

@book{Neukirch,
  author    = {Neukirch, J{\"u}rgen},
  title     = {Algebraic number theory},
  series    = {Grundlehren der mathematischen Wissenschaften},
  volume    = {322},
  publisher = {Springer-Verlag, Berlin},
  year      = {1999}
}

@book{Serre,
  author    = {Serre, Jean-Pierre},
  title     = {Local fields},
  series    = {Graduate Texts in Mathematics},
  volume    = {67},
  publisher = {Springer-Verlag, New York-Berlin},
  year      = {1979}
}

@article{Shishikura,
  author  = {Shishikura, Mitsuhiro},
  title   = {The {H}ausdorff dimension of the boundary of the {M}andelbrot set and {J}ulia sets},
  journal = {Ann. of Math. (2)},
  volume  = {147},
  year    = {1998},
  number  = {2},
  pages   = {225--267}
}

@article{SiqueiraHyperbolic,
  author  = {Siqueira, Carlos},
  title   = {Dynamics of hyperbolic correspondences},
  journal = {Ergodic Theory Dynam. Systems},
  volume  = {42},
  year    = {2022},
  number  = {8},
  pages   = {2661--2692}
}

@article{SiqueiraHausdorff,
  author  = {Siqueira, Carlos},
  title   = {Hausdorff dimension of {J}ulia sets of unicritical correspondences},
  journal = {Proc. Amer. Math. Soc.},
  volume  = {151},
  year    = {2023},
  pages   = {633--645}
}

@unpublished{SiqueiraSimilarity,
  author = {Siqueira, Carlos},
  title  = {Similarity between the {M}ultibrot set and the {J}ulia set of correspondences at {M}isiurewicz points},
  note   = {Preprint, \url{https://arxiv.org/abs/2509.07266}},
  year   = {2025}
}

@article{SiqueiraMisiurewicz,
  author  = {Siqueira, Carlos},
  title   = {Misiurewicz points and subhyperbolicity in unicritical algebraic correspondences},
  journal = {Indiana Univ. Math. J.},
  year    = {2026},
  note    = {To appear. Preprint, \url{https://arxiv.org/abs/2509.05682}}
}

@article{SiqueiraSmania,
  author  = {Siqueira, Carlos and Smania, Daniel},
  title   = {Holomorphic motions for unicritical correspondences},
  journal = {Nonlinearity},
  volume  = {30},
  year    = {2017},
  number  = {8},
  pages   = {3104--3125}
}

@article{vanStrien,
  author  = {van Strien, Sebastian},
  title   = {Misiurewicz maps unfold generically (even if they are critically non-finite)},
  journal = {Fund. Math.},
  volume  = {163},
  year    = {2000},
  number  = {1},
  pages   = {39--54}
}

@book{Washington,
  author    = {Washington, Lawrence C.},
  title     = {Introduction to cyclotomic fields},
  edition   = {Second},
  series    = {Graduate Texts in Mathematics},
  volume    = {83},
  publisher = {Springer-Verlag, New York},
  year      = {1997}
}

@article{BharaliSridharan,
  author  = {Bharali, Gautam and Sridharan, Shrihari},
  title   = {The dynamics of holomorphic correspondences of {$\mathbb{P}^1$}: invariant measures and the normality set},
  journal = {Complex Var. Elliptic Equ.},
  volume  = {61},
  year    = {2016},
  number  = {12},
  pages   = {1587--1613}
}

@article{BullettLomonacoII,
  author  = {Bullett, Shaun and Lomonaco, Luna},
  title   = {Mating quadratic maps with the modular group {II}},
  journal = {Invent. Math.},
  volume  = {220},
  year    = {2020},
  number  = {1},
  pages   = {185--210}
}

@article{BullettLomonacoIII,
  author  = {Bullett, Shaun and Lomonaco, Luna},
  title   = {Mating quadratic maps with the modular group {III}: the modular {M}andelbrot set},
  journal = {Adv. Math.},
  volume  = {458},
  year    = {2024},
  pages   = {Paper No. 109956}
}

@article{BLLM,
  author  = {Bullett, Shaun and Lomonaco, Luna and Lyubich, Mikhail and Mukherjee, Sabyasachi},
  title   = {Mating parabolic rational maps with {H}ecke groups},
  journal = {Proc. Lond. Math. Soc. (3)},
  volume  = {132},
  year    = {2026},
  number  = {3},
  pages   = {Paper No. e70132}
}

@article{DinhKaufmannWu,
  author  = {Dinh, Tien-Cuong and Kaufmann, Lucas and Wu, Hao},
  title   = {Dynamics of holomorphic correspondences on {R}iemann surfaces},
  journal = {Internat. J. Math.},
  volume  = {31},
  year    = {2020},
  number  = {5},
  pages   = {2050036}
}

@article{Ingram,
  author  = {Ingram, Patrick},
  title   = {A finiteness result for post-critically finite polynomials},
  journal = {Int. Math. Res. Not. IMRN},
  year    = {2012},
  number  = {3},
  pages   = {524--543}
}

@article{Lomonaco,
  author  = {Lomonaco, Luna},
  title   = {Parabolic-like mappings},
  journal = {Ergodic Theory Dynam. Systems},
  volume  = {35},
  year    = {2015},
  number  = {7},
  pages   = {2171--2197}
}

@unpublished{PetersenRoesch,
  author = {Petersen, Carsten Lunde and Roesch, Pascale},
  title  = {The parabolic {M}andelbrot set},
  note   = {Preprint, \url{https://arxiv.org/abs/2107.09407}},
  year   = {2021}
}

@article{RiveraLetelier,
  author  = {Rivera-Letelier, Juan},
  title   = {On the continuity of {H}ausdorff dimension of {J}ulia sets and similarity between the {M}andelbrot set and {J}ulia sets},
  journal = {Fund. Math.},
  volume  = {170},
  year    = {2001},
  number  = {3},
  pages   = {287--317}
}

@article{LLMMAdv,
  author  = {Lee, Seung-Yeop and Lyubich, Mikhail and Makarov, Nikolai G. and Mukherjee, Sabyasachi},
  title   = {Schwarz reflections and anti-holomorphic correspondences},
  journal = {Adv. Math.},
  volume  = {385},
  year    = {2021},
  pages   = {Paper No. 107766},
  doi     = {10.1016/j.aim.2021.107766}
}

@article{LLMMEns,
  author  = {Lee, Seung-Yeop and Lyubich, Mikhail and Makarov, Nikolai G. and Mukherjee, Sabyasachi},
  title   = {Dynamics of {S}chwarz reflections: the mating phenomena},
  journal = {Ann. Sci. \'Ec. Norm. Sup\'er. (4)},
  volume  = {56},
  year    = {2023},
  number  = {6},
  pages   = {1825--1881},
  doi     = {10.24033/asens.2568}
}

@article{MjMukherjee,
  author  = {Mj, Mahan and Mukherjee, Sabyasachi},
  title   = {Matings, holomorphic correspondences, and a {B}ers slice},
  journal = {J. \'Ec. polytech. Math.},
  volume  = {12},
  year    = {2025},
  pages   = {1445--1502},
  doi     = {10.5802/jep.315}
}

@article{LuoMjMukherjee,
  author  = {Luo, Yusheng and Mj, Mahan and Mukherjee, Sabyasachi},
  title   = {Teichm\"uller spaces, polynomial loci, and degeneration in spaces of algebraic correspondences},
  journal = {J. Reine Angew. Math.},
  volume  = {839},
  year    = {2026},
  pages   = {151--223},
  doi     = {10.1515/crelle-2026-0051}
}

\end{document}